\documentclass[11pt]{amsart}
\usepackage[T1]{fontenc}
\usepackage{lmodern,microtype,amssymb}
\usepackage[letterpaper,margin=1in]{geometry}
\usepackage[hidelinks]{hyperref}

\newtheorem{theorem}{Theorem}[section]
\newtheorem{lemma}[theorem]{Lemma}
\newtheorem{proposition}[theorem]{Proposition}
\newtheorem{corollary}[theorem]{Corollary}
\theoremstyle{remark}

\numberwithin{equation}{section}
\allowdisplaybreaks[1]
\title[Entire Willmore graphs]{Every entire Willmore graph in $\mathbb R^3$ is a plane}
\author{Yong Luo}
\address{Yong Luo, Mathematical Science Research Center, Chongqing University of
Technology, Chongqing 400054, P.R. China}
\email{yongluo-math@cqut.edu.cn}
\author{Linlin Sun}
\address{Linlin Sun, School of Mathematics and Computational Science and
Hunan Research Center of the Basic Discipline Fundamental Algorithmic Theory
and Novel Computational Methods, Xiangtan University, Xiangtan 411105,
P. R. China}
\email{sunll@xtu.edu.cn}

\date{}
\begin{document}
\begin{abstract}
We prove that every smooth entire Willmore graph in $\mathbb R^3$
is a plane. Without a slope bound, a sequence of rescalings
may approach a cylinder over a free elastica. We classify the
nonnegative Jacobi fields on this cylinder and use the variation
of the normal along the zeros of the mean curvature to estimate
the flux of vertical translations independently of the slope.
\end{abstract}
\maketitle

\section{Introduction}\label{sec:introduction}

Bernstein \cite{Bernstein} proved that every entire minimal
graph in $\mathbb R^3$ is a plane. We prove the corresponding result for the
Willmore functional $\mathcal W=\tfrac14\int H^2\,d\mu$.
Stationarity is understood on each relatively compact domain
for variations supported in its interior. For an immersion
$X$ with unit normal $n$, let $A=-dn$, $H=\operatorname{tr}A$,
$K=\det A$ and $A^\circ=A-\tfrac H2 I$. The Willmore equation is
\[
                 \Delta_\Sigma H+|A^\circ|^2H=0 .
\]

\begin{theorem}\label{thm:main}
If $u\in C^\infty(\mathbb R^2)$ and its graph in $\mathbb R^3$
satisfies the Willmore equation, then $u$ is affine.
\end{theorem}

For a minimal graph the vertical component $v=n\cdot e_3$ of
the upward normal is a positive solution of
$(\Delta_\Sigma+|A|^2)v=0$. Thus the graph is stable, and
Bernstein's theorem also follows from the classification of
complete stable minimal surfaces in $\mathbb R^3$
\cite{dCP,FCS,Pog}. On a Willmore graph, translation still gives
a positive Jacobi field, but the Jacobi operator is of order four.
Rigoli \cite{Rigoli} observed that $v+\tfrac12(X\cdot e_3)H$
solves the same second-order equation as $H$. We use its
positivity along $\{H=0\}$.

Chen and Lamm \cite{CL} proved Theorem~\ref{thm:main} for
$A\in L^2$ and asked whether finite Willmore energy suffices.
The first author and Jun Sun \cite{LS} proved that every entire
graph with $H\in L^2$ has zero total Gauss curvature. Since
$|A|^2=H^2-2K$, this answers their question. Li \cite{Li}
proved planarity for complete Willmore embeddings of $\mathbb C$
with $A\in L^2$. Li and Yin \cite[Corollary~1.2]{LY} obtained
the same conclusion for properly embedded Willmore planes with
$\limsup_{|X|\to\infty}|X||A|$ sufficiently small.

Without integral hypotheses, Chen and Lamm \cite[Appendix]{CL} (see also \cite[Proposition~2.3]{Wu})
settled the case of a function of one variable and Chen and
Li \cite{CLi} the radial case. Bergner and Jakob \cite{BJ}
showed that a smooth Willmore graph over the closure of a
bounded $C^4$ domain is minimal if $H=0$ on the boundary. Wu \cite[Theorem~1.3]{Wu} proved rigidity
for complete Willmore embeddings of the plane with $K\ge0$
and Gauss image in a spherical cap of radius less than $\pi/2$.

Chen, Lamm, Li and Wu \cite[Theorem~1.1]{CLLW} proved that
$\sup_{B_R}|Du|\le M$ implies $R\sup_{B_{R/2}}|D^2u|\le C(M)$.
For entire graphs of arbitrary slope they obtained a linear
lower bound for the growth of the energy on each nodal domain
of $H$. They proved rigidity if $|X||A|$ is bounded or if one
of $H_+,H_-,|A^\circ|$ belongs to $L^p$ for some
$2\le p\le 2+\sqrt2$ \cite[Theorems~1.2, 1.3 and Corollary~5.5]{CLLW}.

Write $\pi$ for horizontal projection. Following
\cite[Lemmas~2.1 and 2.2]{CLLW}, we count the flux of vertical
translations from both sides of each regular nodal arc,
\[
        m(B_R)=2\int_{\{H=0,\,\nabla H\ne0\}\cap\pi^{-1}(B_R)}
                      v|\nabla H|\,d\ell_g .
\]
We prove $m(B_R)\le C/R$. The difficulty is that
$v$ may tend to zero precisely where $H$ changes sign.
For instance, on the cylinder over a free elastica in
Section~\ref{sec:transfer} with vertical $e_z$, $v=H^2/2$. The projection is
one-to-one but loses rank along every nodal line.

We show that the nonplanar limits with zero flux arising in
our rescalings are such cylinders, possibly tilted. Wu's
classification \cite[Theorem~1.1]{Wu} assumes $K=0$. Our limits satisfy
the local curvature comparison \eqref{eq:limit-local}.
Writing $k=(|A|^4+|\nabla H|^2)^{1/4}$ and $D$ for the error
of approximation by a cylinder as in Section~\ref{sec:fitting}, we prove
\[
    r\,m(B_r(\pi p))\le1\quad\Longrightarrow\quad k(p)D(p)\le C/r .
\]
Consider a nearly cylindrical patch $\mathcal U$ of scale $1/k$
with $D\le d\ll1$. In normalized coordinates the integral $V$
of $v$ satisfies $(kd)^2|\pi(\mathcal U)|=(kd)^2\int_{\mathcal U}
v\,d\mu\asymp Vd^2$. This gives the required order of error for
test functions of unit Lipschitz constant on the base.

We obtain \eqref{eq:good-pair} by subtracting
consecutive increments of the stream function between zeros of
$H$. The condition $v\ge0$ at the moving zeros yields a common
conformal approximation on adjacent strips, so the first-order
terms cancel. To recover the factor $V$ even when the rulings
approach the vertical, we classify all nonnegative Jacobi fields
on the cylinder and estimate $v$ relative to its local integral.

\section{The graph equation and nodal flux}\label{sec:prelim}

We write $X(x)=(x,u(x))$, $e=e_3$, $h=X\cdot e$,
$T=\nabla h=e-vn$ and $q=|A^\circ|^2=|A|^2-H^2/2$.
For any choice of $e$ we call $v=n\cdot e$ the angle function.
We use $D$ on the base and $\nabla$, $\Delta=\operatorname{div}_\Sigma\nabla$
on the surface. In graph coordinates, $v=(1+|Du|^2)^{-1/2}$,
$n=v(-Du,1)$, $g=I+Du\otimes Du$ and $v\,d\mu=dx$.
Thus an entire graph is complete. For compactly supported
normal speed $\varphi$, the formulas $\dot H=\Delta\varphi+|A|^2\varphi$
and $\dot{d\mu}=-H\varphi\,d\mu$ give
$2\dot{\mathcal W}=\int_\Sigma\varphi(\Delta H+qH)\,d\mu$.
On a Willmore graph,
\begin{equation}\label{eq:graph-pde}
 H=\operatorname{div}_x(vDu),\qquad
 0=\Delta H+qH=v\operatorname{div}_x(v^{-1}g^{-1}DH)+qH .
\end{equation}
On any immersion $\Delta X=Hn$ and Codazzi give
\begin{equation}\label{eq:angle-identities}
 \Delta h=Hv,\qquad \nabla v=-AT,\qquad
 \Delta v=-|A|^2v-T\cdot\nabla H .
\end{equation}
For $U=v+hH/2$, the product rule gives
\[
 (\Delta+q)U=\tfrac h2(\Delta+q)H,\qquad
 \operatorname{div}(U\nabla H-H\nabla U)=v(\Delta+q)H .
\]
The first identity for Willmore immersions is due to Rigoli
\cite[(16)--(19)]{Rigoli}. We use the second in the form of
Chen, Lamm, Li and Wu \cite[Lemma~2.1]{CLLW}. Put
\begin{equation}\label{eq:stream}
 S=v\nabla H-H\nabla v-\tfrac12 H^2T,\qquad
 dz=\iota_S d\mu,\qquad W=\operatorname{sgn}(H)\,dz .
\end{equation}
Since $S=U\nabla H-H\nabla U$, the form $dz$ is exact on an
entire Willmore graph. This is the translation conservation law
of Rivi\`ere \cite[Theorem~I.1, preprint]{Riv}. With $\vec H=Hn/2$,
$S$ is $-2$ times the vertical component of Bernard's current
\cite[p.~223, (2.3)--(2.4)]{Bernard}. The stationary equation of
Deckelnick and Dziuk \cite[(1.10)]{DD} is
$\partial_i(v^{-1}S^i)=0$ with
$v^{-1}S^i=v g^{ij}\partial_j(H/v)-\tfrac12 vH^2\partial_i u$.

We pair distributions on $\Sigma$ using $d\mu$ and set
\begin{equation}\label{eq:mass}
 \mathcal N=(\Delta+q)|H|,\qquad m=\pi_*(v\mathcal N).
\end{equation}
In the notation of \cite[Lemma~2.2 and (2.13)]{CLLW},
$\pi_*\mathcal N$ is their $\mu$ and $m$ is the weighted measure
in (2.13). In particular
$\mathcal N=2|\nabla H|\,d\ell_g\big|_{\{H=0,\,\nabla H\ne0\}}$.
For the corresponding identity for eigenfunctions see
Sogge and Zelditch \cite[Proposition~1]{SZ}.
Using $\nabla(H|H|)=2|H|\nabla H$ in \eqref{eq:angle-identities},
we obtain
\[
 dW=\operatorname{div}_\Sigma
 \left(v\nabla|H|-|H|\nabla v-\tfrac12 H|H|T\right)d\mu=v\mathcal N .
\]
We identify base functions with their lifts. Thus
\begin{equation}\label{eq:global-pair}
 \int\eta\,dm=\int_\Sigma W\wedge d\eta
 \qquad(\eta\in C_c^1(\mathbb R^2)).
\end{equation}

We adapt the cutoff of \cite[p.~9, (3.5)]{CLLW}. Write $B_r(x)$
for a base disk, $B_r=B_r(0)$ and $B^g_r(p)$ for an intrinsic
ball. For $m\ne0$ and $x\in B_R$ let
\[
 \rho(x)=\sup\{r>0:r\,m(B_r(x))\le1\},\quad
 \omega(x)=\frac{(R^2-|x|^2)_+}{2R},\quad
 P_R^{-1}=\min\{\rho,\omega\}.
\]
Local finiteness and $m\ne0$ give $0<\rho<\infty$, and continuity
from below gives $\rho\,m(B_\rho(x))\le1$. Disk inclusion makes
$\rho$ $1$-Lipschitz, as are $\omega$ and $P_R^{-1}$.

\begin{lemma}\label{lem:absorb}
If for some $R>0$
\begin{equation}\label{eq:target}
 \int \omega^3\,dm\le C\int_{B_R} \omega^2 P_R^2\,dx ,
\end{equation}
then $m(B_{R/2})\le C'/R$, where $C'$ depends only on $C$.
\end{lemma}

\begin{proof}
Fix $0<\delta<1/4$. On $\{\rho\ge\delta\omega\}$ we have
$\omega P_R\le\delta^{-1}$. Elsewhere
$2\rho\,m(B_{2\rho}(x))>1$, whence
\[
 P_R(x)^2=\rho(x)^{-2}
 \le4\int_{B_{2\rho(x)}(x)}\frac{dm(y)}{|x-y|}.
\]
For such $x,y$ we have $\omega(x)\le2\omega(y)$ and
$|x-y|\le4\delta\omega(y)$. Changing the order of integration gives
\begin{align*}
 \int_{B_R}\omega^2P_R^2\,dx
 &\le\pi R^2\delta^{-2}
    +16\int\omega(y)^2 \int_{B_{4\delta\omega(y)}(y)}
                 \frac{dx}{|x-y|}\,dm(y)\\
 &=\pi R^2\delta^{-2}+128\pi\delta\int\omega^3\,dm .
\end{align*}
We choose $128\pi C\delta<1/2$ in \eqref{eq:target} and use
$\omega\ge3R/8$ on $B_{R/2}$.
\end{proof}

We use the scale $k=(|A|^4+|\nabla H|^2)^{1/4}$. Dilating by
$a>0$ multiplies $k$ and the mass of corresponding sets by
$a^{-1}$. All complete immersions below are without boundary.
If $|A|\le M$ on $B^g_1(p)$, choose $r<1/3$ small in terms
of $M$. A minimizing geodesic between points of $B^g_r(p)$
has length $l\le2r$ and stays in $B^g_{3r}(p)$. Its initial
angle with $T_p\Sigma$ is at most $Mr$ and its ambient
acceleration at most $M$. Thus the projected endpoints are at
least $l\cos(Mr)-Ml^2/2\ge l/2$ apart. Lifting radial segments
gives a graph on the tangent disk of radius $r/2$ with bounded
slope and Hessian. Its metric is uniformly elliptic and Lipschitz.
We apply the $W^{2,4}$ interior estimate to $H$ in
\eqref{eq:graph-pde}, then the $C^{2,\alpha}$ estimate to the
centered height, $0<\alpha<1/2$. Iteration gives bounds of every
order on smaller disks \cite[Chapters~6 and 9]{GT}. The scalar
equation for the height is analytic with principal symbol
$v(g^{ij}\xi_i\xi_j)^2$. Hence these graphs are real analytic
by Morrey's interior theorem \cite[Theorem~6.8.1]{Morrey}.

If $k$ is uniformly bounded on each fixed intrinsic ball, we
translate the centers to zero and apply Smith's compactness
theorem \cite[Theorem~4.5]{Smith} at order six. We obtain a
complete pointed limit with at least $C^4$ convergence. The
tangent graph estimates give smoothness. To obtain smooth
convergence we intersect short normals of the limit with the
sheets selected by the comparison embeddings on a larger
compact set. The changes of parameters are $C^1$ close to the
identity, fix the center and agree on overlaps by local uniqueness
in the parameter domain. This works also at self-intersections.
The same estimates give convergence of all derivatives. We retain
the induced orientations. By metric convergence the images of
$B^g_{a+1}$ eventually contain the approximating $a$-balls.

\begin{lemma}\label{lem:app-sign}
A complete connected oriented Willmore immersion with $v\ge0$
and $\mathcal N=0$ is a plane.
\end{lemma}
\begin{proof}
By elliptic regularity and the strong minimum principle,
$(\Delta+q)|H|=0$ implies $|H|>0$ or $H\equiv0$. In the first
case we orient the immersion so that $H>0$. Lamm and Metzger
\cite[Theorem~A.4]{LM} give a round sphere, incompatible with
$v\ge0$ in either orientation. In the second case
$(\Delta+|A|^2)v=0$. If $v\equiv0$, then $Ae=0$ and $H=0$
give $A=0$. Otherwise $U=v>0$ and Rigoli's theorem
\cite[Theorem~1]{Rigoli} applies.
\end{proof}

\begin{lemma}\label{lem:app-unweighted}
On a complete oriented Willmore immersion with $v\ge0$,
$\mathcal N(B^g_{L/k(p)}(p))\ge c\,k(p)$ whenever $k(p)>0$,
for universal $L,c>0$. In particular this ball meets $\{H=0\}$.
\end{lemma}
\begin{proof}
We adapt \cite[Proposition~3.2]{CLLW} to intrinsic balls. If
the assertion fails, take $R_i=i/k(p_i)$ with
$\mathcal N(B^g_{R_i}(p_i))<k(p_i)/i$. At a maximum $q_i$ of
$k(q)(R_i-\operatorname{dist}_g(p_i,q))$ on the closed ball,
the product is at least $i$. Centering at $q_i$ and dilating
by $k(q_i)\ge k(p_i)$ gives $k(0)=1$, $k\le2$ on $B^g_{i/2}$
and $\mathcal N(B^g_{i/2})<1/i$.
The complete limit has $v\ge0$ and $\mathcal N=0$ by testing
$\int |H|(\Delta+q)\varphi\,d\mu$ on fixed compact sets.
This contradicts Lemma~\ref{lem:app-sign}.
\end{proof}

The Jacobi operator, the normal linearization of $\Delta H+qH$,
has principal part $\Delta_g^2$ by the variation formula for $H$.
Its coefficients have uniform bounds of all orders in the tangent
charts above. Translation gives a Jacobi field $v$ since the
tangential variation differentiates the zero function.

\begin{lemma}\label{lem:jacobi-local}
Suppose in local coordinates that $g$ is uniformly elliptic
and the Jacobi operator has uniform coefficient bounds in each
$C^k$. For every Jacobi field $u$ and every sufficiently small
coordinate disk $B_r$ compactly contained in the chart,
\[
 \sum_{j=0}^m r^j\sup_{B_{r/2}}|D^j u|
 \le C_m r^{-2}\int_{B_r}|u|\,dx .
\]
On a connected domain the nonnegative fields of integral one
on a fixed relatively compact disk are precompact in
$C^\infty_{\rm loc}$. The same holds for a sequence of operators
converging smoothly on an exhaustion.
\end{lemma}

\begin{proof}
On rescaling to $B_1$ we absorb the $O(r)$ difference from the
square of the frozen Laplacian in the Fourier $H^4$ estimate for
compactly supported functions. Cutting off between $B_a$ and
$B_{(a+b)/2}$ and interpolating the third-order commutator gives,
for $1/2\le a<b<1$,
\[
 \|u\|_{H^4(B_a)}\le\epsilon\|u\|_{H^4(B_b)}
        +C_\epsilon(b-a)^{-4}\|u\|_{L^2(B_b)} .
\]
We halve the gaps up to an interior radius with $16\epsilon<1$.
Commuting $j$ derivatives costs at most $j+3$ derivatives of $u$.
Induction and Sobolev embedding give the estimates with
$r^{-1}\|u\|_{L^2(B_r)}$ on the right. On disks of radius $b-a$,
\[
 \sup_{B_a}|u|\le \frac C{b-a}
   \left(\sup_{B_b}|u|\int_{B_1}|u|\right)^{1/2}
 \le\tfrac18\sup_{B_b}|u|+\frac C{(b-a)^2}\int_{B_1}|u|.
\]
Iterating as above costs $\sum_{j\ge0}(4/8)^j$. The derivative
estimates follow on smaller disks.

For $u\ge0$ choose coordinates with $g(0)=I$. On rescaling
we have $\Delta_0^2u=E_ru$ with $\|E_r\|_{C^4}\le Cr$ in
coefficient norm. With $t=|x|$ put
\[
 G(t)=\frac{t^4+4t^2-5-(8t^2+4)\log t}{64}\quad(0<t<1),
 \qquad G(t)=0\quad(t\ge1).
\]
Since $G^{(k)}(1)=0$ for $0\le k\le3$, the formula
$\Delta_0\log t=2\pi\delta_0$ gives
\[
 \Delta_0^2G=\mathbf1_{B_1}-\pi\delta_0-\tfrac{\pi}{8}\Delta_0\delta_0,
 \quad
 \int_{B_1}u=\pi u(0)+\tfrac{\pi}{8}\Delta_0u(0)+\int G E_ru .
\]
Near zero we use the interior estimates just proved. Off a
neighborhood of zero we integrate by parts with a smooth cutoff,
using $G\in W^{4,\infty}$ there. Thus $|\int G E_ru|\le Cr\int_{B_1}u$.
Absorbing, rescaling and using the first estimate on $B_{r/2}$ gives
\[
 r^{-2}\int_{B_r}u\le C\big(u(0)+r^2|\Delta_0u(0)|\big)
                  \le C' r^{-2}\int_{B_{r/2}}u .
\]
A finite chain of overlapping disks with successive disks inside
the preceding doubles now gives compactness by the derivative bounds.
\end{proof}

If $u\ge0$ and $u=\Delta_g u=0$ at one point, then $Du=0$ there,
so $\Delta_0u=0$ in orthonormal coordinates at that point. The
disk estimate and connectedness give $u\equiv0$.

\begin{theorem}\label{thm:jacobi-positive}
Every nonnegative Jacobi field on the entire free-elastica
cylinder of Section~\ref{sec:transfer} is a nonnegative multiple
of the square of its profile curvature.
\end{theorem}

\section{Jacobi fields and nodal angles on the cylinder}\label{sec:transfer}

\subsection{Nonnegative Jacobi fields}
On a cylinder $H$ depends only on profile arclength and
$|A^\circ|^2=H^2/2$. Thus the profile is a free elastica
(see \cite{DG} for the one-dimensional graph equation).
In an orthonormal frame $e_x,e_y,e_z$ we write
\begin{gather*}
 X_0=(x(s),y,\kappa(s)),\qquad n_0=(-\kappa',0,\tfrac{\kappa^2}{2}),
 \qquad x'=\tfrac{\kappa^2}{2},\\
 \kappa''=-\tfrac{\kappa^3}{2},\qquad x(0)=\kappa(0)=0,\qquad \kappa'(0)=1 .
\end{gather*}
Then $(\kappa')^2+\frac{\kappa^4}{4}=1$, $H_0=-\kappa$.
Write $P=2\ell$ for the period of $\kappa$,
$s_j=j\ell$, $\epsilon_j=\kappa'(s_j)=(-1)^j$ and $x_j=x(s_j)=jx(\ell)$.
A subscript $j$ denotes restriction to the node $s=s_j$.
With $\Delta_0=\partial_s^2+\partial_y^2$, put
\begin{align*}
 L&=\Delta_0+\tfrac{\kappa^2}{2},\qquad
 \mathcal P=\tfrac{\kappa}{2}L-\kappa'\partial_s,\\
 J&=\Delta_0^2+\partial_s\big(\tfrac{5\kappa^2}{2}\partial_s\big)
   +\tfrac{\kappa^2}{2}\partial_y^2+3(\kappa')^2-\tfrac{\kappa^4}{2}.
\end{align*}
For normal speed $f$ we have
$\delta H=\Delta_0 f+\kappa^2 f$,
$\delta q=\kappa(f_{yy}-f_{ss})-\kappa^3 f$ and
$(\delta\Delta)H_0=(2\kappa\kappa''+(\kappa')^2)f+\kappa\kappa'f_s$.
Thus $Jf=L\,\delta H+(\delta\Delta)H_0-\kappa\,\delta q$.
For $G=Jf$, $p=\mathcal P f$ and $w=f+\kappa p$ we obtain
\begin{equation}\label{eq:opening-decomp}
 \begin{aligned}
 Lp&=\tfrac{\kappa}{2}G,\qquad \mathcal P w=\tfrac{\kappa^3}{4}G,\\
 2Jw&=\kappa^2\Delta_0G+6\kappa\kappa'G_s+
                         (6(\kappa')^2-\kappa^4)G .
 \end{aligned}
\end{equation}
Indeed $L\mathcal P=\frac{\kappa}{2}J$ by expansion and
$\mathcal P(\kappa p)=\frac{\kappa^2}{2}Lp-p$, whence
$2\kappa Jw=L(\kappa^3G)$. The last identity follows by
continuity. Evaluating $\mathcal P w$ and its derivative at the nodes gives
\[
 p_j=-\epsilon_j(f_s)_j,\qquad w_j=f_j,\qquad (w_s)_j=0,\qquad
 (w_{ss})_j=(w_{yy})_j .
\]

A subscript $\zeta$ denotes substitution of $\zeta$ for $\partial_y$.
Let $D_L(\zeta),D_{\mathcal P}(\zeta)$ denote the traces of the
transfer matrices between consecutive nodes for $L_\zeta u=0$
in data $(u,u')$ and $\mathcal P_\zeta u=0$ in $(u,u''')$.
For the latter we solve $J_\zeta u=0$ with data $(a,0,\zeta^2a,b)$.
Indeed
\[
 L_\zeta\mathcal P_\zeta=\tfrac{\kappa}{2}J_\zeta,\qquad
 \big(\mathcal P_\zeta u,(\mathcal P_\zeta u)'\big)_j
 =\epsilon_j\big(-u',(\zeta^2u-u'')/2\big)_j .
\]
Uniqueness for $L_\zeta$ and continuity of $J_\zeta u$ thus give
all smooth solutions of $\mathcal P_\zeta u=0$ across the nodes.
The matrices repeat at each node and have determinant one.
For $L_\zeta$ this follows from the constant Wronskian.
For $\mathcal P_\zeta$ the Wronskian divided by $\kappa^2$ is
constant between nodes and tends at both ends to half the
determinant of the nodal data. The antiperiodic solutions
$\kappa,\kappa'$ give $D_L(0)=D_{\mathcal P}(0)=-2$.

Write $(\mathsf T a)_j=a_{j-1}+a_{j+1}$ and $U_D=\mathsf T-D(\partial_y)$
for either trace, abbreviating the two operators by $U_L,U_{\mathcal P}$.
We test against $\psi(y)=\operatorname{sech}(\delta_\psi y)$
for $\delta_\psi>0$ sufficiently small. In the pairings
\begin{align}
 \langle (U_D a)_j,\psi\rangle
 &=\langle a_{j-1}+a_{j+1},\psi\rangle
   -\langle a_j,D(-\partial_y)\psi\rangle ,\label{eq:opening-three}\\
 \mathcal W_j(a)&=\langle (U_L^2 U_{\mathcal P}^2 a)_j,\psi\rangle ,
 \label{eq:opening-weights}
\end{align}
all three weights in the first line and all nine in the second
are positive and comparable to $\psi$.

Let $B(t,r;\zeta)$ transfer the Cauchy data of $L_\zeta$ or
$J_\zeta$ from $s_j+r$ to $s_j+t$, $|t|,|r|\le\ell$. It is
entire and even in $\zeta$. Dividing the $k$th derivative by
$(1+|\zeta|)^k$ gives a system of norm $O(1+|\zeta|)$, hence
$|B|+|D_L|+|D_{\mathcal P}|\le Ce^{C|\zeta|}$. Cauchy's estimate
on $|\zeta|=n$ bounds each Taylor coefficient of order $n$ by
$CA^n/n!$. For $m$ factors the absolute contributions of total
order $n$ sum to at most $C^m(mA)^n/n!$. On disks of radius
$(2\delta_\psi)^{-1}$ Cauchy's estimate gives
$|\psi^{(n)}|\le C n!(2\delta_\psi)^n\psi$ on the real axis.
Taking $2mA\delta_\psi<1$ for all products below gives absolute
convergence on the test, even with extra derivatives or polynomial
factors, which cost only powers of $1+n+|y|$. At zero frequency
we get $\mathsf T+2$ and $(\mathsf T+2)^4$, with positive
coefficients. The remaining terms contribute $O(\delta_\psi^2\psi)$
by evenness. The bounds hold also for translates of $\psi$.

For $Lu=F$ or $Ju=F$ write $\mathbf u(r)$ for the column of
Cauchy data at $s_j+r$ and $e_d$ for the last coordinate vector.
The backward equation for $B$ and integration by parts in $y$ give
\[
 \frac{d}{dr}\langle\mathbf u(r),
 B(t,r;-\partial_y)^{\mathsf T}\Psi\rangle
 =\langle F(s_j+r,\cdot),e_d^{\mathsf T}
 B(t,r;-\partial_y)^{\mathsf T}\Psi\rangle .
\]
We take $\Psi$ to be a coordinate vector times any test above.
Cutting off in $y$ and integrating from $0$ to $t$ is justified
for data and sources of growth $O(e^{\eta|y|})$ locally uniformly
in $s$, $\eta<\delta_\psi$, since the boundary terms tend to zero.
Adding the first components at $t=\pm\ell$ and using
$M+M^{-1}=(\operatorname{tr}M)I$ for the nodal matrices gives,
for $Lu=F$,
\[
 |\langle (U_L u)_j,\psi\rangle|\le
 C\int_{|s-s_j|\le\ell}|F|\psi\,ds\,dy .
\]
For $U_{\mathcal P}w$ we use the $J$ equation with initial data
$(w,0,w_{yy},w_{sss})_j$, obtaining the same estimate with
$F=Jw$. In particular, for $e=(0,\beta,\gamma)$ and
$\tau_j(f)=\gamma p_j-\beta(w_y)_j$,
\begin{align}
 \mathcal W_j(\tau(f))&=\mathcal R_{e,j}(Jf),\notag\\
 |\mathcal R_{e,j}(G)|&\le C|e|\int_{|s-s_j|\le4\ell}
                  \sum_{a=0}^2|\partial^aG|\,\psi\,ds\,dy .\label{eq:opening-R}
\end{align}
We define $\mathcal R_{e,j}$ for arbitrary $G$ by using one
$U_L$ on $p$ with source $\kappa G/2$ and one $U_{\mathcal P}$
on $w$ with source $Jw$ as in \eqref{eq:opening-decomp}. We move
the remaining factors and $\partial_y$ onto the test, obtaining
a bilinear form in $e,G$. For $\mathcal W_j(yp),\mathcal W_j(yw_y)$
replace $|e|\psi$ by $(1+|y|)\psi$ since
$U_D^2(ya)=yU_D^2a-2D'(\partial_y)U_Da$.
Thus if $J\phi=0$ with polynomial growth and $\tau_j(\phi)\ge0$
at every node, positivity of the weights gives $\tau_j(\phi)=0$
for all $j$.

Let $\sigma_2$ be the second Dirichlet eigenvalue of
$-\partial_s^2-\frac{\kappa^2}{2}$ on $(0,\ell)$.

\begin{lemma}\label{lem:opening-strips}
Suppose $u$ is smooth and zero at every node, and on each closed
strip between nodes $|u|+|u_s|\le C_j e^{\eta|y|}$ with
$0<\eta<\min\{\frac{\pi}{\ell},\sqrt{\sigma_2}\}$.
If $Lu=0$, then $u=\kappa(A+By)$. If $\mathcal P u=0$, then $u=0$.
\end{lemma}

\begin{proof}
On $(0,\ell)$ the first eigenfunction is $\kappa$ with
eigenvalue zero. For $Lu=0$ each Dirichlet coefficient satisfies
$c''=\sigma c$. The growth bound eliminates all $\sigma\ge\sigma_2$.
Continuity of $u_s$ gives the same affine factor on every strip.

If $\mathcal P u=0$, then $u_s=0$ at the nodes, so $h=u/\kappa$
vanishes there and $|h|\le C_j'e^{\eta|y|}$ by the bound for $u_s$.
Inside the strip $\Delta_0h=2(\kappa'/\kappa)^2h$.
For $\eta<\omega<\pi/\ell$ the positive harmonic function
$\delta\cos(\omega(s-s_j-\ell/2))\cosh(\omega y)$ dominates
$\pm h$ on the boundary of long rectangles. We apply the maximum
principle \cite[Chapter~3]{GT} and let $\delta\downarrow0$.
\end{proof}

\begin{proof}[Proof of Theorem~\ref{thm:jacobi-positive}]
We first exclude nonzero nonnegative solutions $e^{\zeta y}h(s)$
with $\zeta\in\mathbb R\setminus\{0\}$ and $h(s+\ell)=b h(s)$,
$b>0$. Put $\rho=\zeta^2$. If $b=1$, periodic self-adjointness gives
\[
 \rho(1+\rho^2)\int_0^\ell h
 =\int_0^\ell hJ_\zeta(\rho-\tfrac{\kappa^2}{2})
 =\int_0^\ell(\rho-\tfrac{\kappa^2}{2})J_\zeta h=0 .
\]
If $b\ne1$, $w=h+\kappa\mathcal P_\zeta h$ has multiplier $b$
and satisfies $\mathcal P_\zeta w=0$. On each open strip set
$F=\kappa'/\kappa$, $B=(F^2+\rho)^{1/2}$. From
$(F')^2=F^4+1$ and $F''=2F^3$ we obtain
\[
 \mathcal P_\zeta(\kappa u)=\tfrac{\kappa^2}{2}
       (u''+(\rho-2F^2)u),\qquad
 B''+(\rho-2F^2)B=\rho(1+\rho^2)B^{-3}.
\]
Set $a=|\kappa| B=((\kappa')^2+\rho\kappa^2)^{1/2}>0$,
$\theta(0)=0$ and $\theta'=\kappa^2/a^2$. As $B^2\theta'=1$,
\[
 \mathcal P_\zeta(a f(\theta))=
 \frac{\kappa^5}{2a^3}\big(f''(\theta)+\rho(1+\rho^2)f(\theta)\big).
\]
The sine and cosine modes are smooth and bounded across all nodes
and form a basis since $\theta(s)=s^3/3+O(s^5)$ near zero. Thus $w=0$
by iteration of the multiplier in both directions. Now
$h=-\kappa p$ with $p=\mathcal P_\zeta h$ and $L_\zeta p=0$.
As $h\ge0$, $p$ vanishes at every change of sign of $\kappa$.
Integrating $\kappa L_\zeta p-pL_0\kappa$ on $(0,\ell)$ gives
$\rho\int_0^\ell h=0$, again impossible.

By Lemma~\ref{lem:jacobi-local}, $m_0(u)=\int_{B_1}u>0$
for every nonzero nonnegative solution, and those with
$m_0(u)=1$ form a compact convex set $\mathcal C$ in
$C^\infty_{\rm loc}$. Set $\mathcal T u(s,y)=u(s,y+1)$.
If for some $q>1$ the quantity $q^{-n}m_0(\mathcal T^n u)$
is unbounded on $\mathcal C\times\mathbb N$, it tends to infinity
along some $n\to\infty$, $u_n\in\mathcal C$.
Then
\[
 v_n=\sum_{k=0}^n q^{-k}\mathcal T^k u_n,\qquad
 m_0(v_n)\to\infty,\qquad \mathcal T v_n\ge q(v_n-u_n).
\]
A limit point of $v_n/m_0(v_n)$ belongs to the compact convex
set $\{u\in\mathcal C:\mathcal T u\ge q u\}$, invariant under
$u\mapsto\mathcal T u/m_0(\mathcal T u)$. Schauder--Tychonoff
gives $\mathcal T u=ru$ for some $r\ge q$. The compact convex
set of such solutions for this $r$ is invariant under normalized
translation by $\ell$ in $s$. A second fixed point satisfies
$u(s+\ell,y)=bu(s,y)$ with $b>0$. For $\zeta=\log r$ we get
the excluded nonzero solution
\[
 \int_0^1 e^{-\zeta t}u(s,y+t)\,dt
   =e^{\zeta y}\int_0^1 e^{-\zeta t}u(s,t)\,dt
\]
by periodicity. Thus the bound holds. Taking $q=e^\delta$,
reflecting in $y$ and applying compactness to the normalized
integer translates, we obtain for every $S<\infty$, $\alpha$ and
$\delta>0$
\[
 |\partial^\alpha u(s,y)|\le C_{\delta,S,\alpha}m_0(u)e^{\delta|y|}
 \qquad (|s|\le S).
\]

For $u\ge0$ with $Ju=0$ put $p=\mathcal P u$ and $w=u+\kappa p$.
Then $Lp=\mathcal P w=Jw=0$ by \eqref{eq:opening-decomp}.
Since $w_j=u_j\ge0$, the identity
$\langle(U_{\mathcal P}w)_j,\psi\rangle=0$ with positive weights
gives $w_j=0$. Lemma~\ref{lem:opening-strips} gives $w=0$.
Again $-\kappa p=u\ge0$ forces $p_j=0$. The lemma now gives
$p=\kappa(A+By)$ with $B=0$ by nonnegativity of $u$.
\end{proof}

\subsection{Nodal angles and infinitesimal deformations}
For a unit vector $e=(0,\beta,\gamma)$ put $b=(0,\gamma,-\beta)$,
\[
 K_b(Y)=|Y|^2 b-2(b\cdot Y)Y,\qquad
 M_{\lambda b}(Y)=\frac{Y+\lambda |Y|^2 b}{1+2\lambda b\cdot Y+\lambda^2|Y|^2}.
\]
Let $E(e)$ be the span of the normal components along $X_0$ of
\begin{equation}\label{eq:opening-E}
 e_x,\quad e_z,\quad Y,\quad e_x\times Y,\quad e\times Y,\quad K_b(Y).
\end{equation}
These six functions are independent on every open set. Up to
constant factors the first four are $\kappa',\kappa^2,D_0,y\kappa^2$
and the fifth is $\gamma y\kappa'-\beta\kappa F_0$, where
$D_0=-x\kappa'+\kappa^3/2$ and $F_0=\kappa'+x\kappa/2$.
The four functions $\kappa',\kappa^2,D_0,\kappa F_0$ have distinct
orders $0,2,3,1$ at zero. The last field has $y^2$ coefficient
$-\frac{\beta\kappa^2}{2}$ or, for $\beta=0$, equals $-2\gamma yD_0$.
The assertion follows by analyticity.

\begin{proposition}\label{lem:fit-endpoints}
Let $r_i\downarrow0$, $\frac{R_i}{\log\frac{1}{r_i}}\to\infty$ and
$Y_i=X_0+g_i n_0$ be Willmore on $(-R_i,R_i)^2$. Suppose
\[
 \sum_{a=0}^6|\partial^a g_i|(z)\le C r_i(1+|z|)^N,\qquad
 \frac{g_i}{r_i}\longrightarrow\phi\quad\text{in }C^6_{\rm loc},
 \qquad z=(s,y).
\]
Let $e_i=(0,\beta_i,\gamma_i)\to e$ be unit vectors,
$b_i=(0,\gamma_i,-\beta_i)$ and $\lambda_i^2=o(r_i)$.
If the induced normal $\widetilde\nu_i$ on $M_{\lambda_i b_i}(Y_i)$
satisfies $\widetilde\nu_i\cdot e_i\ge0$, then $\phi\in E(e)$.
\end{proposition}

\begin{proof}
By local convergence $J\phi=0$ and $\gamma\ge0$. Write $Z_j(g)$
for $\nu\cdot e_i$ along the zero curve of $H$ near $s_j$
on $Y=X_0+g n_0$, parametrized by $y$. Since $(H_0)_s=-\epsilon_j$
and $(n_0)_s=0$ there, the root has first variation
$\epsilon_j(\Delta_0g)_j$ and
$\dot Z_j(g)=-\gamma_i\epsilon_j(g_s)_j-\beta_i(g_y)_j=\tau_j(g)$
with $e=e_i$. Denote the quadratic terms in $Z_j$ and
$\mathcal E=\Delta H+qH$ by $Q_j^{\rm n}$ and $-N_2$. Locally,
\begin{equation}\label{eq:opening-Taylor}
 Z_j(g)=\tau_j(g)+Q_j^{\rm n}(g)+O(\|g\|_{C^6}^3),\qquad
 \mathcal E(g)=Jg-N_2(g)+O_{C^2}(\|g\|_{C^6}^3).
\end{equation}
Normalizing $n_0-g_s(X_0)_s/(1+\kappa g)-g_y e_y$ and evaluating
at the moving root gives
\[
 Q_j^{\rm n}(g)=
 \left[\tfrac{\gamma_i}{2}(g_{yy}^2-g_{ss}^2)
             -\beta_i\epsilon_j g_{sy}\Delta_0g\right]_j .
\]

For an immersion $Y$ with normal $\nu$, write
$\mathcal D=1+2\lambda b_i\cdot Y+\lambda^2|Y|^2$ and
$C_b=\lambda b_i\cdot\nu+\lambda^2Y\cdot\nu$.
The map $M_{\lambda b_i}$ has length factor $\mathcal D^{-1}$
and transforms $\nu$ into
$\nu+2\lambda(Y\cdot\nu)b_i-2C_b M_{\lambda b_i}(Y)$. Thus
\begin{equation}\label{eq:opening-mobius}
 \widetilde v=v-\frac{2(Y\cdot e_i)C_b}{\mathcal D},\qquad
 \widetilde H=\mathcal D(H+2\partial_\nu\log \mathcal D)=\mathcal D H+4C_b .
\end{equation}
For any conformal map $\Phi$ with length factor $\Omega$ we use
$\widetilde\nu=\Omega^{-1}d\Phi(\nu)$. Then
$\widetilde{\mathcal E}=\Omega^{-3}\mathcal E$. Indeed
$H^2/4=|A^\circ|^2/2+K$, so invariance of $|A^\circ|^2d\mu$
and Gauss--Bonnet preserve the first variation for variations
fixed near the boundary. Normal speed and area scale by $\Omega$
and $\Omega^2$.

Fix $j$ and take $|y|\le\rho_i=C_*\log(1/r_i)$. All fixed powers
of $1+\rho_i$ times $r_i+|\lambda_i|$ tend to zero. Both the old
and transformed roots are uniformly simple there. We suppress $i$,
writing $e=e_i$, $b=b_i$, and allow polynomial factors in
$1+|y|$ in the errors.
At the old root, with $p=\mathcal P g$, $w=g+\kappa p$,
we have $b\cdot\nu=-\beta p_j-\gamma(w_y)_j+O(r^2)$,
$Y\cdot\nu=-\epsilon_j x_j+O(r)$ and $Y\cdot e=\beta y+O(r)$.
By \eqref{eq:opening-mobius} the new root is displaced by
$O(\sigma)$, $\sigma=|\lambda|r+\lambda^2$. At the old root
$\partial_s\widetilde v=O(r+\lambda^2)$ since $(n_0)_s=0$ at
the reference node. Thus changing roots costs
$O((r+\lambda^2)\sigma+\sigma^2)$ in $\widetilde v$. Writing
$\widetilde Z_j$ for the transformed nodal angle and using
$\mathcal D^{-1}=1-2\lambda\gamma y+O(|\lambda|r+\lambda^2)$,
we obtain
\begin{align*}
 \widetilde Z_j-Z_j
  &=2\beta y\lambda(\beta p_j+\gamma(w_y)_j)
    +2\beta y\epsilon_j x_j\lambda^2(1-2\lambda\gamma y)\\
  &\quad+O(|\lambda|r^2+\lambda^2r+\lambda^4).
\end{align*}
Since $\lambda_i^2=o(r_i)$, dividing by $r_i$ on compact sets gives
$\tau_j(\phi)\ge0$ for the limiting $e$. Hence $\tau_j(\phi)=0$
by \eqref{eq:opening-R}.

The mixed and cubic terms need not be $O(r^2)$.
Since $(\mathsf T+2)(\epsilon_j x_j)=0$, each $U_D$ acts
on the accompanying polynomial in $y$ by $-D(\partial_y)-2$,
lowering its degree by at least two. Hence $\mathcal W_j$
annihilates the explicit $\lambda^2,\lambda^3$ terms on the full line.

Take $\delta_\psi C_*>1$ and cut off $g_i$ smoothly in the outer
two units of $|y|\le\rho_i$. There its derivatives through order
six are $O_j(r_i(1+\rho_i)^N)$. By \eqref{eq:opening-R} and its
version with a factor $y$, the cutoff errors and omitted polynomial
tails cost at most $C_jr_i(1+\rho_i)^{N'}e^{-\delta_\psi\rho_i}=o(r_i^2)$.
For $|s-s_j|\le4\ell$ and $|y|\le\rho_i-2$ the Willmore equation
and \eqref{eq:opening-Taylor} give
\[
 \sum_{a=0}^2|\partial^a(Jg_i/r_i^2)|\le C_j(1+|y|)^{2N},
 \qquad Jg_i/r_i^2\longrightarrow N_2(\phi)\quad\text{in }C^2_{\rm loc}.
\]
Thus the mixed term contributes $O_j(|\lambda_i|r_i^2)+o(r_i^2)$.
After division by $r_i^2$ the integrated errors are bounded by
$C_j(r_i+|\lambda_i|+\lambda_i^2/r_i+(\lambda_i^2/r_i)^2)+o(1)=o(1)$.
Applying \eqref{eq:opening-R} at $e_i$ before passing to $e$, we
obtain by dominated convergence
\begin{equation}\label{eq:fit-weight-limit}
 \lim_i r_i^{-2}\mathcal W_j
   (\mathbf 1_{\{|y|\le\rho_i-2\}}\widetilde Z)
 =\mathcal W_j(Q^{\rm n}(\phi))+\mathcal R_{e,j}(N_2(\phi))
 =:\mathcal Q_j(\phi).
\end{equation}
No rate of convergence of $e_i$ enters this identity.

At the new root $\widetilde H=0$, so by \eqref{eq:angle-identities}
and $\widetilde A^2=\tfrac12|\widetilde A|^2 I$,
\[
 2|\nabla\widetilde v|^2=|\widetilde A|^2(1-\widetilde v^2).
\]
On any fixed bounded interval $I$ in $y$ the nodal value is $o(1)$.
On a slightly larger rectangle the metric tends to the Euclidean
metric and $\widetilde v\to\gamma\kappa^2/2$ in $C^2$. For $F\ge0$
on $B_a$, Taylor expansion along $-DF(0)$ gives
$|DF(0)|\le F(0)/t+t\sup_{B_a}|D^2F|/2$ for $0<t<a$.
Optimizing at fixed $a$ with $F=\widetilde v$ gives
$|\nabla\widetilde v|^2\le C(\gamma+o_{i,j,I}(1))\widetilde Z_j$
at the root. The central weight in $\mathcal W_j$ is bounded
below on $I$ independently of $j$. Since all weights and all
transformed nodal angles are nonnegative,
\[
 \int_I \frac{|\widetilde A|^2}{r_i^2}\,dy
 \le C_I(\gamma+o_{i,j,I}(1))\,r_i^{-2}
 \mathcal W_j(\mathbf 1_{\{|y|\le\rho_i-2\}}\widetilde Z).
\]
The covariant trace-free second fundamental form scales by
$\mathcal D^{-1}$. Before transformation its values at the two
roots differ by $o_{j,I}(r_i)$ since their separation is
$O_{j,I}(|\lambda_i|r_i+\lambda_i^2)$. At the old root
$A^\circ=A$. The $yy,sy$ entries of $A_0$ vanish identically,
and the corresponding entries of $A/r_i$ converge to
$(\phi_{yy},\phi_{sy})_j$. By \eqref{eq:fit-weight-limit},
\begin{equation}\label{eq:opening-I}
 \int_I (|\phi_{yy}|^2+|\phi_{sy}|^2)(s_j,y)\,dy
 \le C_I\gamma\,\mathcal Q_j(\phi).
\end{equation}
We have taken $i\to\infty$ for fixed $j$. Periodicity of the
limiting metric and angle makes $C_I$ independent of $j$.

We claim that for every Jacobi field $\phi$ of polynomial growth
in $y$ on bounded $s$-intervals with $\tau(\phi)=0$,
\begin{equation}\label{eq:opening-invariance}
             \mathcal Q_j(\phi+\sigma)=\mathcal Q_j(\phi)
                        \qquad(\sigma\in E(e)).
\end{equation}
For a normal graph $t\phi+t^2g+O(t^3)$ whose coefficients grow
polynomially through six derivatives, \eqref{eq:opening-Taylor}
and $\mathcal W_j(\tau(g))=\mathcal R_{e,j}(Jg)$ give
\[
 \mathcal Q_j(\phi)=\mathcal W_j([t^2]Z)-\mathcal R_{e,j}([t^2]\mathcal E).
\]
Here $[t^2]$ extracts the quadratic coefficient and we use the
right side of \eqref{eq:fit-weight-limit} to define $\mathcal Q_j$.
Since $Z,\mathcal E$ vanish through first order, reparametrization
starting at the identity preserves these coefficients.

We realize $\sigma$ by $G_t M_{ta b(t)}$ where $G_t$ is a
similarity starting at the identity, rotating first about $e_x$
and then about $e$. For its rotation $O_t$ put
$e(t)=O_t^Te=(0,\beta(t),\gamma(t))$ and
$b(t)=(0,\gamma(t),-\beta(t))$. Applying these maps to
$X_0+t\phi n_0$ gives normal velocity $\phi+\sigma$ and preserves
$[t^2]\mathcal E$ by conformal covariance. Normal projection on
each compact rectangle gives Taylor coefficients agreeing on
overlaps and growing polynomially in $y$ by differentiation at
zero. For $p=\mathcal P\phi$, $w=\phi+\kappa p$, the expansion
of $\widetilde Z-Z$ shows that the linear term still vanishes
and the change in $[t^2]Z_l$ is
\[
 \dot\gamma p_l-\dot\beta(w_y)_l+
 2\beta y\big[a(\beta p_l+\gamma(w_y)_l)+a^2\epsilon_l x_l\big].
\]
The first two terms pair to zero by \eqref{eq:opening-R}, the
mixed term by its commutator formula and the last term by the
polynomial cancellation above. This proves \eqref{eq:opening-invariance}.

As $Lp=\mathcal P w=0$ and $\gamma p_j=\beta(w_y)_j$,
it suffices to prove
\begin{equation}\label{eq:opening-two}
                   (p_y)_j=(w_{yy})_j=0\quad\text{for all }j.
\end{equation}
Indeed Lemma~\ref{lem:opening-strips} applied to $p_y,w_{yy}$ gives
\[
 p=p(s,0)+\kappa(Ay+\tfrac12 By^2),\qquad
 w=w(s,0)+y w_y(s,0).
\]
By direct substitution and linear independence, $\kappa',D_0$ span the smooth
kernel of $\mathcal P_0$ containing $w(\cdot,0),w_y(\cdot,0)$.
As $L_0 p(\cdot,0)=-B\kappa$, integrating
$(\kappa p_s-\kappa'p)_s=-B\kappa^2$ at $y=0$ gives
$\epsilon_j p(s_j,0)=p(0,0)+2B x_j$. Writing $w_y(s,0)=C\kappa'+E D_0$,
we obtain $\gamma p(0,0)=\beta C$ and $2\gamma B=-\beta E$.
These are two independent constraints on the eight parameters
for every inclination. The six fields in \eqref{eq:opening-E}
solve $J\phi=0$ by conformal invariance. Direct substitution
gives $\tau_j=0$, $(w_{yy})_j=(\phi_{yy})_j=0$ and
$(p_y)_j=-\epsilon_j(\phi_{sy})_j=0$. They therefore span the
subspace satisfying \eqref{eq:opening-two} and $\tau=0$.

If $\gamma=0$, \eqref{eq:opening-I} gives \eqref{eq:opening-two}
directly. If $\beta=0$, then $e=e_z$ and $p_j=0$, so
$p=\kappa(A+By)$ by Lemma~\ref{lem:opening-strips}. Since
$-\kappa p\in E(e)$, \eqref{eq:opening-invariance} gives
$\mathcal Q_j(\phi)=\mathcal Q_j(w)$. On $Y=X_0+tw n_0$ we use
$U=v+(Y\cdot e_z)H/2$ from Section~\ref{sec:prelim}. At $t=0$
we have $U=0$ and
\[
 \dot U=-\kappa'w_s-\tfrac14\kappa^3w
         +\tfrac{\kappa}{2}(\Delta_0 w+\kappa^2w)=\mathcal P w=0 .
\]
Since $(\Delta_g+q)U=\tfrac12(Y\cdot e_z)\mathcal E$ and $U$
equals the angle on the moving nodes, the quadratic coefficient
$U_2$ satisfies $LU_2=-\kappa N_2(w)/2$ and $(U_2)_j=Q_j^{\rm n}(w)$.
This source is the negative of the $L$ source in
\eqref{eq:opening-R} for $G=N_2(w)$, and $\beta=0$. Hence
$\mathcal W_j(Q^{\rm n}(w))=-\mathcal R_{e_z,j}(N_2(w))$, so
$\mathcal Q_j(w)=0$. Again \eqref{eq:opening-I} gives
\eqref{eq:opening-two}.

Suppose $\beta\gamma\ne0$. We prove
\begin{equation}\label{eq:opening-separation}
 D_{\mathcal P}(i\xi)<-2<D_L(i\xi)\quad(\xi\in\mathbb R\setminus\{0\}),
 \qquad D_L(i\xi)-D_{\mathcal P}(i\xi)\ge c\xi^2\quad(|\xi|\le1).
\end{equation}
Put $h=\ell/2$, $\mu=\xi^2$, $R=\operatorname{diag}(1,-1)$.
For either equation let $M$ take the nodal data at zero to
$(u(h),u'(h))$. Reflection across $h$ gives the full matrix
$(RMR)^{-1}M$ with trace $4M_{11}M_{22}/\det M-2$.
For $L_{i\xi}$ write $f,g$ for the solutions with identity
initial matrix. At $\mu=0$ they are $F_0,\kappa$, positive on
$(0,h]$. Since
\[
 (\kappa g'-\kappa'g)'=\mu\kappa g,\qquad
 (F_0 f'-F_0'f)'=\mu F_0 f ,
\]
comparison gives $f\ge F_0$, $g\ge\kappa$. Thus
$g'(h)=\frac{\mu}{\kappa(h)}\int_0^h\kappa g\,ds\ge c\mu$
and $D_L(i\xi)+2=4f(h)g'(h)\ge c'\mu$.

For $\mathcal P_{i\xi}$ take the identity initial matrix in
$(u,u''')$ and write the solutions as $\kappa f,\kappa g$.
With $F=\kappa'/\kappa$ they solve $u''=(2F^2+\mu)u$,
with $f=s^{-1}-\mu s/2+O(s^3)$ and $g=s^2/6+O(s^3)$.
Thus $fg'-f'g=1/2$ and $g,g'>0$, so $\det M=\kappa(h)^2/2>0$
and $M_{22}>0$. For $\mu>0$ set $v=F-\mu\kappa/2$.
By $F''=2F^3$,
\[
 v''-(2F^2+\mu)v
 =\mu\left(\frac{1-\kappa'}{\kappa}+\frac{\mu\kappa}{2}\right)>0 .
\]
As $v-f=O(s^3)$, both $(v-f)/g$ and $g^2((v-f)/g)'$ start
at zero. Since $(g^2((v-f)/g)')'=g(v''-(2F^2+\mu)v)>0$,
we have $f(h)<v(h)=-\mu\kappa(h)/2<0$. Hence $M_{11}<0$,
which proves \eqref{eq:opening-separation}.

We take the Fourier transform in $y$. Interior estimates give polynomial
growth of all derivatives on bounded $s$-intervals. On each bounded
frequency interval we can therefore multiply the transformed
Cauchy data by the inverse fundamental matrices in distributions.
The two nodal recurrences and $\gamma p_j=\beta(w_y)_j$ give
$(D_L(i\xi)-D_{\mathcal P}(i\xi))\widehat p_j=0$.
By evenness, analyticity and \eqref{eq:opening-separation} the
multiplier is $\xi^2$ times a smooth nowhere zero function.
Division on compactly supported tests gives $(p_{yy})_j=0$.
Lemma~\ref{lem:opening-strips} yields $p_{yy}=\kappa(A+By)$,
so $L_0p_y(\cdot,0)=-B\kappa$. The same Wronskian identity gives
$(p_y)_j=\epsilon_j(E_1+2B x_j)$.
Two fields with the same pair $(E_1,B)$ differ by an element of
$E(e)$ since $\gamma(p_y)_j=\beta(w_{yy})_j$ gives
\eqref{eq:opening-two} for their difference.

To eliminate this pair we use a helicoidal deformation.
Let $\Phi_y^t$ be the flow of the Killing field
$e_y+t e\times Y$ and set
\[
 Y_t(s,y)=\Phi_y^t(X_0(s,0)+u_t(s)n_0(s)),\qquad
 u_t(0)=u_t'(0)=u_t'''(0)=0,\qquad u_t''(0)=-\gamma t .
\]
By invariance under the flow the Willmore equation reduces at
$y=0$ to an ODE whose coefficient of $u_t^{(4)}$ is
$(g^{ss})^2\langle\nu,n_0\rangle$, equal to one at $t=0$, $u_0=0$.
Smooth dependence gives solutions for small $t$ on each compact
$s$-interval, with derivatives at $t=0$ agreeing on overlaps.
At the origin the metric is Euclidean and $n=-e_x$.
Since $Y_{yy}=t e\times Y_y$, the diagonal curvature entries
are $-\gamma t,\gamma t$, so $H=v=0$ there. The rotation fixes
$e$, hence $H,v$ and the coordinate components of $S$ in
\eqref{eq:stream} are independent of $y$. Thus
$\partial_s(\sqrt{\det g}\,S^s)=0$ and $S^s=0$ by its value
at the origin. At every nearby simple zero of $H$ we obtain
$0=v g^{ss}H_s$, so $v=0$.

The normal velocity $\phi^h$ is the normal component of
\[
 \left.\partial_t Y_t\right|_{t=0}
  =\dot u_0 n_0+y\,e\times X_0(s,0)+\tfrac12 y^2 e\times e_y .
\]
It is a Jacobi field with
$\phi^h_y=\gamma y\kappa'-\beta\kappa F_0$,
$(\phi^h_{sy})_j=-\beta$ and $(\phi^h_{yy})_j=\gamma\epsilon_j$.
Its pair is $(\beta,0)$. Expanding the rigid motion and normal
projection gives polynomial coefficients in $y$ through second
order. Since $Z=\mathcal E=0$, the coefficient formula above
gives $\tau(\phi^h)=0$ and $\mathcal Q_j(\phi^h)=0$.

Finally $\phi^{(k)}(s,y)=\phi(s+s_{2k},y)$ has pair
$(E_1+2B x_{2k},B)$ and zero linearized traces. By periodicity
and \eqref{eq:opening-invariance},
\[
 \mathcal Q_{2k}(\phi)=\mathcal Q_0(\phi^{(k)})
 =\mathcal Q_0\left(\phi+\frac{2B x_{2k}}{\beta}\phi^h\right)
 =O(1+|k|),
\]
since $\mathcal Q_0(\phi^h)=0$. Applying \eqref{eq:opening-I}
on a fixed interval of positive length gives
$|E_1+2B x_{2k}|^2=O(1+|k|)$. As $x_{2k}=2k x(\ell)$, we get
$B=0$. Then $\mathcal Q_j(\phi)=\mathcal Q_j((E_1/\beta)\phi^h)=0$
by \eqref{eq:opening-invariance}. A final application of
\eqref{eq:opening-I} gives $E_1=0$ and proves \eqref{eq:opening-two}.
\end{proof}

\section{Second-order approximation near a cylinder}\label{sec:fitting}

We use Bryant's quartic \cite{Bryant} (see also \cite{LMR}) to compare a Willmore immersion
$F$ with normal $\nu$ to conformal images of $X_0$. In
$\mathbb R^3\oplus\mathbb R^2$ with quadratic form $|X|^2+2ab$
on $(X,a,b)$ put
\[
 p=(F,1,-\tfrac12|F|^2),\qquad n=(\nu,0,-F\cdot\nu),\qquad
 Y=n+\tfrac H2p .
\]
We extend the pairing complex bilinearly. Since
$\nabla^2p=A n-g(0,0,1)$ and $dn=-dp\circ A$, Codazzi and the
Willmore equation give
\[
 dY=\tfrac p2dH-dp\circ A^\circ,\qquad dY\cdot dY=\tfrac q2 g,
 \qquad \Delta_gY=\tfrac p2\Delta_gH-qn=-qY .
\]
In a positive conformal coordinate $\zeta$, $Y_{\zeta\zeta}\perp Y,Y_\zeta$
gives the quartic transformation law for
$Q=(Y_{\zeta\zeta}\cdot Y_{\zeta\zeta})\,d\zeta^4$.
Since $Y_{\zeta\bar\zeta}\parallel Y$, we have
$Y_{\zeta\zeta}\cdot Y_{\zeta\zeta\bar\zeta}=0$.
Thus $Q$ is holomorphic. It is also M\"obius invariant.
Indeed rotations act on $X$, and translations, dilations and
inversion act on the line of $p$ by the isometries
\[
 (X,a,b)\longmapsto
 (X+ac,a,b-c\cdot X-\tfrac12a|c|^2),\quad
 (X,a/t,tb),\quad (X,-2b,-a/2),
\]
respectively. Rescaling $p$ preserves the span of
$p,dp,p_{\zeta\bar\zeta}$, whose unit normal is $\pm Y$.
On $X_0$ translation invariance makes the holomorphic coefficient
in $\zeta=s+iy$ constant. At $s=0$ we get $Y_{\zeta\zeta}=ip_y/4$ from
$2Y_s=-\kappa'p+\kappa p_s$, $2Y_y=-\kappa p_y$. Thus
$-16Q=(ds+i\,dy)^4$.

Off the zeros of $Q$ we integrate a fourth root of $-16Q$ to
obtain a natural coordinate $w=s+iy$, unique up to translation
and multiplication by a fourth root of unity. Set
$K_0=|F_s|^{-1}=2|Q|_g^{1/4}$, so $g=K_0^{-2}|dw|^2$ with
$|f\,d\zeta^4|_{e^{2\omega}|d\zeta|^2}=|f|e^{-4\omega}$.
By a disk in these coordinates we mean a parameter disk on which
the inverse of $w$ extends as a local diffeomorphism, possibly many-to-one.
If $K_0\ge m>0$ on $B_R^g(p)$ and smaller closed balls are compact,
we obtain the disk $B_{mR}$ in natural coordinates centered at $p$. On the finite
cover of fourth roots the chosen root $\alpha$ is closed and
$|\alpha(V)|=K_0|V|_g$. From a fixed lift of $p$ solve
$\alpha(\dot\gamma_z)=z$ for $|z|<mR$. The speed bound $|z|/m<R$
gives existence up to time one. For $\Phi(z)=\gamma_z(1)$ we have
$\Phi(tz)=\gamma_z(t)$, so the radial primitive of $\Phi^*\alpha$
is $z$ and $\Phi^*\alpha=dz$.

Fix $R_0>100(1+P)$. On a disk in natural coordinates about $p_*$ containing
$\overline B_{R_0}$, minimize the $C^8(\overline B_{R_0})$ distance
from $K_0(p_*)(F(w)-F(0))$ to
\begin{equation}\label{eq:fit-calibration}
 O\big(X_0(s+t,y)-X_0(t,0)\big),\qquad
 O\in SO(3),\quad Oe_x\perp e,\quad 0\le t\le P ,
\end{equation}
allowing all four choices of root. If the disk exists and the
minimum is less than a fixed small $d_0<1$, we denote it by
$D(p_*)$. Otherwise, in particular at zeros of $Q$, put $D=1$.
Translating the closed disk inside the chart shows that
$\{D<1\}$ is open. We allow
a jump of $D$ at the threshold. Translations and positive dilations
preserve $D$, while $K_0$ scales as inverse length. In $D\eta$ we
retain $D$ for differentiation on the base.

\begin{lemma}\label{lem:fit-geometry}
For $D<1$, the axes of minimizing charts in \eqref{eq:fit-calibration}
agree on overlaps up to simultaneous reversal. At each center
\begin{equation}\label{eq:fit-scale}
 cK_0\le |A|+|\nabla_g H|^{1/2}\le CK_0,\qquad
 |\nabla_g\log K_0|\le CK_0D .
\end{equation}
For two such centers at natural distance at most one in a common chart,
align the axes and choose a common origin on the overlap.
The models differ by at most $C(D_1+D_2)$ in relative scale,
phase modulo $P$, rotation and normalized position.
\end{lemma}

\begin{proof}
On $X_0$ we have $|A|=|\kappa|$, $|\nabla H|=|\kappa'|$ and
$|(X_0)_s|=1$. Comparison through three derivatives and rescaling give
\eqref{eq:fit-scale}. Normalizing by speed at an overlap point
excludes a quarter-turn since
\[
 (X_0)_{yy}=(X_0)_{yyy}=0,\qquad
 |(X_0)_{ss}|+|(X_0)_{sss}|\ge|\kappa|+|\kappa'|\ge c>0 .
\]
This fixes the profile axis on each disk in $\{D<1\}$. Simultaneous reversal preserves the family by
$\kappa(\ell-s)=\kappa(s)$ and a half-turn about $e_z$.
Speed determines scale. After normalization, $-H,-H_s$ determine
phase with a uniform Lipschitz bound since $(\kappa,\kappa')$
parametrizes a regular simple closed curve of period $P$.
The oriented tangent frame and one value determine rotation
and position with the same bound.
\end{proof}

Write $S_R=(-R,R)^2$.

\begin{proposition}\label{prop:fit-natural}
Suppose a Willmore immersion satisfies $v=n\cdot e\ge0$ for a fixed
unit vector $e$ on a disk of radius $c_0d^{-\alpha}$ in natural
coordinates, with $D\le C_0d$ and $C_0^{-1}\le K_0\le C_0$.
Here $\alpha,c_0,C_0>0$ are fixed and $d>0$ is sufficiently small.
In compatible natural coordinates with profile direction $s$,
the immersion differs on each fixed central disk by $O_{C^m}(d^2)$
from
\begin{equation}\label{eq:fit-model}
 p+cO M_{\lambda b}\big(X_0(s+t,y+u)\big),\qquad
 O^Te=(0,\beta,\gamma),\quad b=(0,\gamma,-\beta),
\end{equation}
for every fixed $m$. Here $O\in SO(3)$, $c\asymp1$,
$|t|+|u|\le C$ and $|\lambda|\le Cd$. Undoing the ambient maps
gives a normal graph $X_0+g n_0$ near a reference node with
\begin{equation}\label{eq:fit-loggraph}
 \sum_{a=0}^m|\partial^a g|(z)\le C_m d^2(1+|z|)^N
 \qquad\text{on } S_{C_*\log^2(1/d)}
\end{equation}
for any prescribed $C_*$ and $m$, with $N$ independent of $d$
and the inclination. After matching origins and branches, the
normal graph and natural coordinates differ by $O_{C^m}(d^2)$
on fixed central disks.
\end{proposition}

\begin{proof}
We normalize by \eqref{eq:fit-calibration}, shifting $s$ a bounded
distance and translating both surfaces to put a reference node
with $\kappa'=1$ at zero. Now $e\perp e_x$.
Fix $0<\delta<\min\{\alpha,1/4\}$ and put $L_d=d^{-\delta}$.
Along the segment from the original center to $z\in S_{2L_d}$
take $O(1+|z|)$ steps of length at most one. By
Lemma~\ref{lem:fit-geometry} successive models differ by $O(d)$
in their parameters on the overlap. Since $X_0$ is periodic up
to translation, comparison at $z$ costs a factor $C(1+|z|)$.
Summing gives
\[
 \sum_{a=0}^8|\partial^a(F-X_0)|(z)\le Cd(1+|z|)^2=o(1).
\]
As $x$ increases strictly onto $\mathbb R$, the cylinder is
embedded modulo its two translations and has a uniform tubular
neighborhood. Projection has parameter $z+E(z)$ with the same
bound for $E$ through order seven. For $w\in S_{L_d}$ the map
$z\mapsto w-E(z)$ contracts $\overline B_1(w)$ into itself.
Differentiating the fixed point equation gives a normal graph
$X_0+f n_0$ with $|\partial^a f|(w)\le Cd(1+|w|)^2$ for $a\le7$.
One unit inside, the same estimate holds at each fixed order.
Indeed the tangent graphs of Section~\ref{sec:prelim} give uniform
higher bounds by tubular projection. Averaging the linearization
of the Willmore equation along $tf$, $0\le t\le1$, gives a
homogeneous equation for $f$ with principal symbol uniformly
close to $|\xi|^4$. The interior estimates in the proof of
Lemma~\ref{lem:jacobi-local} bound $|\partial^m f|(w)$ by
$C_m\sup_{B_1(w)}|f|$.

For $q=(Pj,n)\in P\mathbb Z\times\mathbb Z$ translation by $q$
preserves $E(e)$ in \eqref{eq:opening-E}. For $a=X_0(q)$ we have
\[
 K_b(X+a)-K_b(X)=K_b(a)-2(b\cdot a)X+2(a\times b)\times X ,
\]
where $a\times b=-n\beta e_x+jx(P)e$, and translation along the
ruling is tangential.
For each such $q\in S_{L_d/2}$ let $h_q$ be the $L^2$ projection
of $f$ onto $E(e)$ on $B_q^*=q+S_{10(1+\ell)}$. Put
$r_q=\|f-h_q\|_{C^6(\overline B_q^*)}$ and $d_q=d(1+|q|)^2$.
In the basis centered at $q$, the Gram matrices on this square
and its overlaps with neighbors have uniformly bounded inverses
by independence on open sets and compactness of the directions.
Thus the coefficients of $h_q$ are $O(d_q)$, and those of
$h_q-h_{q'}$ are $O(r_q+r_{q'})$ for neighbors $q,q'$.
Quadratic growth of the basis gives
\begin{equation}\label{eq:fit-step}
 \sum_{a=0}^6|\partial^a(h_q-h_{q'})|(z)
 \le C(1+|z-q|)^2(r_q+r_{q'}).
\end{equation}

Fix $M>4+2/\delta$. We claim $r_q\le Cd^2(1+|q|)^M$.
Otherwise choose $d_i\downarrow0$ with
$B_i=\max_q r_q d_i^{-2}(1+|q|)^{-M}\to\infty$.
At a maximizer $q_i$ put $r_i=r_{q_i}$, $a_i=d_{q_i}$.
Since $r_q\le Cd_q$, outside $S_{L_{d_i}/4}$ the ratio is
$O(d_i^{-1}L_{d_i}^{2-M})=o(1)$. Thus $q_i$ lies inside and
\[
 d_i^2\le r_i\le Ca_i=O(d_i^{1-2\delta}),\qquad
 \frac{a_i^2}{r_i}=\frac{(1+|q_i|)^{4-M}}{B_i}\longrightarrow0 .
\]
Write $f_i=f(q_i+\cdot)$, $h_i=h_{q_i}(q_i+\cdot)$, translating
the cylinder by $-X_0(q_i)$. Since $r_q\le r_i(1+|q-q_i|)^M$,
summing \eqref{eq:fit-step} along $O(1+|z|)$ lattice steps from
$q_i$ to a square containing $q_i+z$ and adding the last error gives
\begin{equation}\label{eq:fit-telescope}
 \sum_{a=0}^6|\partial^a(f_i-h_i)|(z)\le Cr_i(1+|z|)^{M+3}
\end{equation}
on any fixed multiple of $S_{\log^2(1/d_i)}$.

Let $e_i$ denote the vertical in the normalized frame. As in the
proof of \eqref{eq:opening-invariance}, we realize $h_i$ as the
linear term in the normal displacement under $G_i M_{\lambda_i b_i'}$,
where
\[
 G_i(X)=p_i+c_iO_iX,\qquad
 e_i'=O_i^Te_i=(0,\beta_i',\gamma_i'),\qquad b_i'=(0,\gamma_i',-\beta_i').
\]
We rotate first about $e_x$, then about $e_i$, so $e_i'\perp e_x$
exactly. The parameters $p_i,c_i-1,O_i-I,\lambda_i$ are $O(a_i)$.
Undo these maps and write the resulting graph as $X_0+g_i n_0$.
On a slightly smaller square we have
\begin{equation}\label{eq:fit-inverse-error}
 \sum_{a=0}^6|\partial^a(g_i-f_i+h_i)|(z)\le Ca_i^2(1+|z|)^{N_1}.
\end{equation}
Indeed the inverse maps in tubular coordinates give
$(z+E_i,f_i-h_i+R_i)$. Since $a_i(1+|z|)^N=o(1)$ there for
every fixed $N$, the rational denominators stay near one and
their reciprocals have polynomially bounded derivatives.
The inverse normal velocity is $-h_i$. Taylor expansion in
the parameters and $f_i$ thus gives, for some fixed $N$,
\[
 \sum_{a=0}^7|\partial^a E_i|\le Ca_i(1+|z|)^N,\qquad
 \sum_{a=0}^6|\partial^a R_i|\le Ca_i^2(1+|z|)^N .
\]
The inverse parameter change differs from the identity by
the first bound through order six. Since
$|\partial^a(f_i-h_i)|\le Ca_i(1+|z|)^2$ for $a\le7$,
composition gives \eqref{eq:fit-inverse-error} with $N_1=N+2$.

By \eqref{eq:fit-telescope} and \eqref{eq:fit-inverse-error},
$g_i/r_i$ has uniform polynomial bounds through order six.
The transformed graphs are Willmore, so the interior estimates
above give a smooth local limit along a subsequence with
$e_i,e_i'\to e_\infty$. Since $a_i^2=o(r_i)$, the limit has
$C^6$ norm one on $\overline B_0^*$ and is $L^2$ orthogonal
to $E(e_\infty)$ there. Yet $M_{\lambda_i b_i'}(X_0+g_i n_0)$
has nonnegative angle function in direction $e_i'$, $\lambda_i^2=o(r_i)$ and
$\log(1/r_i)\le2\log(1/d_i)$. Proposition~\ref{lem:fit-endpoints}
therefore puts the limit in $E(e_\infty)$, a contradiction.

We now sum \eqref{eq:fit-step} from zero with $r_q\le Cd^2(1+|q|)^M$
and undo the maps for $h_0$, whose parameters are $O(d)$.
This proves \eqref{eq:fit-loggraph} through order six and then
at every fixed order by the same interior estimates.

In graph parameters $Q$ depends smoothly on the first four
derivatives of the immersion. Indeed we may use the covariant
Hessian of $Y$ on vectors of type $(1,0)$, since multiples of
$Y_\zeta$ drop out of its square. By M\"obius invariance and
\eqref{eq:fit-loggraph} through order $m+4$, the root of $-16Q$
on fixed disks is $ds+i\,dy+O_{C^m}(d^2)$ in graph coordinates.
The parameter changes are $C^1$ close to the identity after the
initial shift, fixing the branch. Integrating and inverting on
smaller disks leaves a bounded translation up to $O_{C^m}(d^2)$.
Absorbing it into $t,u$ and reversing the initial normalization
gives \eqref{eq:fit-model}.
\end{proof}

\section{The angle function and the curvature scale}\label{sec:relative}

Under the hypotheses of Proposition~\ref{prop:fit-natural} suppose
$v>0$. Near a vertical ruling $v$ can be smaller than the error
in \eqref{eq:fit-model}. We match graph and natural coordinates
at a reference node and put $t(s)=x'(s)=\kappa^2/2$ and
$V=\int_{B_1(0)}v\,ds\,dy$ in graph parameters.
On fixed central rectangles all constants below are independent
of $V$ and the inclination.

\begin{proposition}\label{prop:relative-angle}
In either set of matched coordinates, for each fixed $m$,
\begin{equation}\label{eq:relative-angle}
 \frac vV=(a_0+a_1y)t(s)+O_{C^m}(d),\qquad
 a_0\asymp1,\qquad a_1=o(1).
\end{equation}
At each fixed reference node in graph coordinates, for every
bounded interval $I$ we have $\int_I v(s_j,y)\,dy\le C_{j,I}Vd^2$.
\end{proposition}

\begin{proof}
Write $F=p+cO M_{\lambda b}(Y)$, $Y=X_0+g n_0$ as in
Proposition~\ref{prop:fit-natural}. Set
$\mathcal D=1+2\lambda b\cdot Y+\lambda^2|Y|^2$ and
$u=\mathcal D v/V$.
Pulling back vertical translation gives a Willmore variation of
$Y$ with normal speed $\mathcal D v/c$ since the length factor
is $c/\mathcal D$. Thus $J_Yu=0$ exactly. On fixed rectangles
$\mathcal D=1+O_{C^m}(d)$.

Choose $\eta>0$ with $6\eta$ below both $\delta_\psi$ and the growth threshold
in Lemma~\ref{lem:opening-strips}. Put $R=\log^2(1/d)$ and take
the graph on $S_{4R}$. For $q\in(P\mathbb Z\times\mathbb Z)\cap S_{3R}$
put $U_q=\int_{B_1(q)}u$. Uniformly in $q$,
\[
 \frac{u(q+z)}{U_q}\longrightarrow
 \frac{t(s)}{\int_{B_1(0)}t}\quad\text{in }C^\infty_{\rm loc}.
\]
Indeed, for any sequence of such centers the translated operators
converge locally smoothly to $J$ by periodicity and
\eqref{eq:fit-loggraph}, since $d^2(1+R)^N\to0$.
Lemma~\ref{lem:jacobi-local} gives compactness on the exhaustion,
and Theorem~\ref{thm:jacobi-positive} and normalization determine
the limit. Hence neighboring integrals have ratio $1+o(1)$
uniformly. Along a lattice path of at most $C(1+|q|)$ steps,
each logarithmic ratio is eventually bounded by $\eta/C$.
Since $U_0=1+O(d)$ we get $U_q\le C_\eta e^{\eta|q|}$.
Thus on $S_{2R}$ for every fixed $m$,
\begin{equation}\label{eq:relative-growth-u}
 |\partial^m u|\le C_m e^{\eta|z|},\qquad
 |\partial^m Ju|\le C_m d^2 e^{2\eta|z|}.
\end{equation}
Indeed $Ju=(J-J_Y)u$, and on $B_1(z)$ the coefficients of
$J-J_Y$ are $O_{C^m}(d^2(1+|z|)^N)$ by \eqref{eq:fit-loggraph}
through order $m+4$.

For $z_0=(s_j,y_0)\in S_R$ multiply $u$ by a nonnegative smooth
cutoff in $|y-y_0|\le R/2$, equal to one except in the outer
unit layers, with uniformly bounded derivatives. Call the product
$f$. We apply \eqref{eq:opening-three} with $D=D_{\mathcal P}$
and test $\psi(y-y_0)$ to $w=f+\kappa\mathcal P f$.
By \eqref{eq:opening-decomp}, $w_j=f_j$ and
$|Jw|\le C\sum_{a=0}^2|\partial^a Jf|$. The three weights are
positive, the central one bounded below for $|y-y_0|\le1$.
The transfer estimate and \eqref{eq:relative-growth-u} give
\[
 \int_{y_0-1}^{y_0+1}u(s_j,y)\,dy
 \le Cd^2e^{2\eta|z_0|}+Ce^{\eta|z_0|-(\delta_\psi-\eta)R/2}
 \le C d^2e^{2\eta|z_0|}.
\]
Here the interior integral uses $\delta_\psi>2\eta$ and the
second term comes from the cutoff layers. Since $u\ge0$,
Taylor's inequality and the local $C^2$ bound
give $|\partial u|^2\le Ce^{\eta|z_0|}u$ there. Cauchy--Schwarz
yields
\begin{equation}\label{eq:relative-traces}
 \int_{y_0-1}^{y_0+1}(u+d|\partial u|)(s_j,y)\,dy
 \le Cd^2e^{2\eta|z_0|}.
\end{equation}
Since $\mathcal D\asymp1$, this proves the nodal estimate for $v$.

On the lattice squares $B_q^*$ of Proposition~\ref{prop:fit-natural}
let $h_q$ be the $L^2$ projection of $u$ onto
$E_*=\operatorname{span}\{t,(y-q_y)t\}$ and $r_q$ the $C^6$ error.
We claim $B_d=\max_{q\in S_{R/2}} r_q e^{-3\eta|q|}\le Cd$
over lattice centers.
Otherwise take a sequence with $B_d/d\to\infty$ and maximizers $q$.
By \eqref{eq:relative-growth-u}, $r_q\le Ce^{\eta|q|}$, so
$|q|=O(\log(1/d))$. For each lattice center $q'\in S_{R/2}$,
$r_{q'}\le r_q e^{3\eta|q'-q|}$. We sum as in
\eqref{eq:fit-step}--\eqref{eq:fit-telescope}, now with a linearly
growing basis. A path monotone in each coordinate to a square
containing $q+z$ stays within $|z|+O(1)$ of $q$. Thus on $S_{R/4}$,
\[
 f(z)=\frac{(u-h_q)(q+z)}{r_q},\qquad
 |f(z)|\le C(1+|z|)^2e^{3\eta|z|}.
\]
By periodicity and $Jt=J(yt)=0$, on compact sets
$Jf=O_{C^m}(d^2 e^{-\eta|q|}/B_d)=o(1)$.
Interior estimates give a smooth local limit $\phi$ along a
subsequence with $J\phi=0$, $\|\phi\|_{C^6(\overline B_0^*)}=1$
and $\phi\perp E_*$ in $L^2(B_0^*)$.
As $h_q$ vanishes doubly at each node, \eqref{eq:relative-traces}
gives for fixed $j,I$
\[
 \int_I(|f|+|f_s|)(s_j,y)\,dy
 \le C_{I,j}\frac{d e^{2\eta|q|}}{r_q}
 =C_{I,j}\frac d{B_d}e^{-\eta|q|}\longrightarrow0 .
\]
Thus $\phi=\phi_s=0$ at all nodes. By \eqref{eq:opening-decomp},
$p=\mathcal P\phi$ and $w=\phi+\kappa p$ satisfy
$Lp=\mathcal P w=0$ with zero traces. On each strip their
derivatives have growth at most $C_j e^{4\eta|y|}$ by interior
estimates. Lemma~\ref{lem:opening-strips} gives $w=0$ and
$p=\kappa(A+By)$, so $\phi=-2t(A+By)\in E_*$, a contradiction.

Now $B_d\le Cd$. Summing from zero and using
\eqref{eq:relative-growth-u} and interior estimates gives
$u-h_0=O_{C^m}(d)$ on fixed rectangles. For $h_0=(a_0+a_1y)t$
the limit at zero gives $(a_0,a_1)\to((\int_{B_1}t)^{-1},0)$.
Dividing by $\mathcal D$ proves \eqref{eq:relative-angle},
also in natural coordinates by Proposition~\ref{prop:fit-natural}.
\end{proof}

\begin{corollary}\label{cor:relative-node}
On each fixed segment of a zero curve $\mathcal Z$ of $H$ near a
reference node, $\int_{\mathcal Z} v|\nabla H|\,d\ell_g\le CVd^2$.
\end{corollary}
\begin{proof}
Simplicity of the reference zero and \eqref{eq:fit-model} give
displacement $O_{C^1}(d)$. Since $t'(s_j)=0$, we have
$|\partial_s v|\le CVd$ throughout this neighborhood by
\eqref{eq:relative-angle}. The displacement thus costs $O(Vd^2)$.
Apply the nodal estimate and the uniform bounds for $|\nabla H|$
and arclength density.
\end{proof}

\begin{proposition}\label{prop:base-comparison}
Suppose $kD\le C_0$ over a base domain $\Omega$ of a Willmore
graph. If the segment from $\pi p$ to $\pi q$ has length at most $L$
and its unit neighborhood lies in $\Omega$, then
$k(p)\le C(C_0,L)(1+k(q))$.
\end{proposition}

\begin{proof}
At a point $p$ with unit base margin and $k(p)$ sufficiently large
we have $D(p)<1$, hence $K_*=K_0(p)\asymp k(p)$. We claim that
every lift $p'$ with $|\pi p'-\pi p|<c/K_*$ satisfies $D(p')<1$ and
\begin{equation}\label{eq:base-comparison}
 \left|\log\frac{K_0(p')}{K_*}\right|\le C/K_* .
\end{equation}
Dilate by $K_*$ and put $d=1/K_*$. Now $kD\le C_0d$.
Where $k>C_0d$ we have $D<1$ and
$|\nabla\log K_0|\le CK_0D\le Cd$ by \eqref{eq:fit-scale}.
Consider a center with $D<1$ within base distance $1/(2d)$ of $p$
with $1/2\le K_0\le2$. On its intrinsic $c_0/d$-ball we have
$1/4<K_0<4$ and $k>C_0d$. Indeed up to a first exit
$\log K_0$ varies by at most $Cc_0<\log2$. Since $k\ge c'K_0$
before exit, continuity precludes $k$ reaching $C_0d$ for small $d$.
Taking $c_0<1/2$ keeps the ball over a compact base disk.
Section~\ref{sec:fitting} gives a disk of radius
$c_0/(4d)$ in natural coordinates with $D\le Cd$. Thus Propositions~\ref{prop:fit-natural}
and \ref{prop:relative-angle} apply uniformly on fixed patches
about all these centers.

Set $B=H^4/4+|\nabla H|^2$. By the cylindrical first integral
and \eqref{eq:fit-model}, $B=K_0^4+O(d)$ and $|\nabla B|\le Cd$.
On $|H|\ge1$ we claim
\begin{equation}\label{eq:base-peak}
 |\xi B|+|\xi H|\le Cd,\qquad |D^{\rm amb}_\xi n|=o(1),\qquad
 \xi=-\nabla H-\frac{H^2}{2v}T .
\end{equation}
Using matched coordinates on a patch, fix $V$ there and put
$a=c^2(a_0+a_1y)$ in \eqref{eq:relative-angle}. On $p+cOX_0$,
\[
 H=-\kappa/c,\qquad \Delta a=\langle\nabla a,\nabla H\rangle=0,
 \qquad (\Delta+|A|^2)H^2=2|\nabla H|^2 .
\]
These identities hold up to $O_{C^3}(d)$ on the patch, so
\eqref{eq:relative-angle} and \eqref{eq:angle-identities} give
\[
 \frac vV=\frac{aH^2}2+O_{C^3}(d),\qquad
 \frac{TH}{V}=-(\Delta+|A|^2)\frac vV
 =-a|\nabla H|^2+O_{C^1}(d).
\]
Thus $v/V\asymp1$ on $|H|\ge1$ and $\xi H=O(d)$.
Since $A\nabla H=H\nabla H+O(d)$ and $a_1=o(1)$,
\[
 D^{\rm amb}_\xi n=A\nabla H-\frac{H^2}{2v}\nabla v
 =-\frac{H^2}{2a}\nabla a+O(d)=o(1).
\]
Using $\nabla T=vA$ and $\nabla|\nabla H|^2=-H^3\nabla H+O(d)$,
we get
\begin{align*}
 \frac{TB}{V}
 &=H^3\frac{TH}{V}+2\left\langle\nabla H,\nabla\frac{TH}{V}\right\rangle
    -2\frac vV\langle A\nabla H,\nabla H\rangle\\
 &=(-1+2-1)aH^3|\nabla H|^2
    -2|\nabla H|^2\langle\nabla H,\nabla a\rangle+O(d)=O(d).
\end{align*}
Here model orthogonality gives $\langle\nabla H,\nabla a\rangle=O(d)$
even with only $a_1=o(1)$. Hence $|TB|/v=O(d)$, proving
\eqref{eq:base-peak} uniformly as $V\to0$.

If \eqref{eq:base-comparison} fails, choose $c=1/i$, $C=i$,
$K_*\ge i$ before dilation. In dilated units the offending
projections approach $\pi p$, but there $D=1$ or
$|\log K_0|/d>i$. On fixed rectangles about $p$ we have
$K_0=1+O(d)$ and, along a subsequence, smooth convergence to a
unit cylinder. For a nonvertical ruling its projection in horizontal
axes is $(x(s),\gamma y-\beta\kappa(s))$ up to translation.
Since $\gamma\ne0$, this is a homeomorphism onto the plane.
A fixed rectangle therefore covers a neighborhood of $\pi p$
on the approximating graphs by degree, contradicting uniqueness
of lifts.

For a vertical ruling, follow the horizontal unit tangent
$\pm(n\times e)/\sqrt{1-v^2}$ from $p$ a bounded distance to a
point converging to a crest $\kappa=\sqrt2$. This is possible by
smooth convergence of the field. With the new center at zero the
limiting horizontal section is
$\gamma(s)=x(s)e_1+(\kappa(s)-\sqrt2)e_2$,
where we shift phase and origin so that $\kappa(0)=\sqrt2$,
$x(0)=0$. Here $e_1,e_2$ are the horizontal advance and oscillation
directions. At the new center $K_0=1+O(d)$, $H\to-\sqrt2$ and
$n\to e_2$.

From this center follow $\xi$ for bounded times $\tau$ of either
sign. Since $\pi_*T=-v\pi n$, we have
$\pi_*\xi=\pi\big(\tfrac12 H^2n-\nabla H\big)$.
Until exit from the region $D<1$, $1/2\le K_0\le2$, $|H|\ge1$,
this speed is bounded, so the path stays over a fixed compact
base disk. Its lift is compact on each graph and $v>0$ there,
giving continuation up to exit. Integrating \eqref{eq:base-peak}
gives $B=1+O(d)$, $H=-\sqrt2+o(1)$ and $n=e_2+o(1)$ uniformly.
Thus $K_0=1+O(d)$ and $k\ge c'>C_0d$, excluding exit.
As $|\nabla H|^2=B-H^4/4=o(1)$, the projection is
$\tau e_2+o(1)$.

From each point of this path follow the horizontal field for
bounded arclength $s$, choosing the sign so that
$\pm e_2\times e=e_1$. For any sequence $\tau_i\to\tau$, translate
the starting points vertically to height zero. A subsequence of
their patches converges to a unit cylinder at a crest with normal
$e_2$. Its advance is horizontal and perpendicular to $e_2$, so
the ruling is vertical. Reversing both axes if necessary gives
advance $e_1$. Since $v\to0$ on the patches, the horizontal field
converges smoothly. Continuous dependence gives existence on
bounded $s$-intervals and convergence of the projections to
$\gamma(s)+\tau e_2$. This argument for arbitrary $\tau_i\to\tau$
gives uniform convergence on compact rectangles. The sections
depend continuously on $(s,\tau)$ on each graph and
$K_0=1+O(d)$ along them by the intrinsic gradient bound.
The limiting map is a homeomorphism since $x$ is strictly
increasing onto $\mathbb R$. Choose a rectangle containing the
limiting parameter of $p$ in its interior. The degree near its
projection remains $\pm1$, again a contradiction.

Finally traverse the original segment in steps of length
$c/(2K_0)$ until $k$ reaches the fixed threshold or the segment
ends. By \eqref{eq:base-comparison} each full step changes
$\log K_0$ by at most $2C/c$ times its length. The steps cannot
accumulate since $K_0$ stays bounded, and the final partial step
changes $\log K_0$ by a bounded amount. Comparison with $k$ gives
the assertion.
\end{proof}

\section{Cylindrical approximation and nodal mass}\label{sec:detection}

\subsection{Turning of projected period chords}

\begin{lemma}\label{lem:macro}
There is no sequence of smooth entire Willmore graphs with
intrinsic balls $B^g_{R_i}(o_i)$ on which
\[
 K_0(o_i)=1,\quad d_i=D(o_i)\to0,\quad R_i d_i\to\infty,
 \qquad kD\le C d_i .
\]
\end{lemma}

\begin{proof}
Let $a=x(P)$. In compatible natural coordinates let $U$ be
the unit direction of the horizontal projection of
$F(s+P/2,y)-F(s-P/2,y)$. For $D<1$ this projection is
nonzero by \eqref{eq:fit-calibration}. For a continuous angle
$\theta$ of $U$ oriented by $e$, set
\[
 \Gamma=e\cdot\left(U\times\frac{F_y}{|F_y|}\right),\qquad
 \Lambda=\frac{\theta(s+P/2,y)-\theta(s-P/2,y)}{2a}.
\]
Reversing both axes preserves $\Gamma$ and negates $\Lambda$.
Comparison with the same model gives
$|\Lambda|+|\partial\Gamma|\le CD$ and $\Gamma\ge-CD$,
since on the model $\Gamma$ equals $v$ at a crest.

In the frame of \eqref{eq:fit-model}, suppress the bounded
shifts of $s,y$ and write $b=e\times e_x$. We expand
$M_{\lambda b}(X)=X+\lambda(|X|^2b-2(b\cdot X)X)+O(\lambda^2)$.
Since $x(s\pm P/2)=x(s)\pm a/2$ and $\kappa(s\pm P/2)=-\kappa(s)$,
the first variation of the chord perpendicular to $e_x$ is
$2a x(s)b$ before scaling. Thus, up to $O_{C^1}(d^2)$ by
Proposition~\ref{prop:fit-natural},
\begin{align*}
 \log K_0&=-\log c+2\lambda(\gamma y-\beta\kappa),\qquad
 U=e_x+2\lambda x(s)b,\\
 \frac{F_y}{|F_y|}&=e_y-2\lambda\big(\gamma x(s)e_x+
                         (\beta y+\gamma\kappa)e_z\big),\\
 \Gamma&=\gamma+2\lambda\beta(\beta y+\gamma\kappa).
\end{align*}
We obtain
\begin{align}
 \Lambda&=\lambda+O(d^2),\quad
 |\partial\Lambda|+|\theta_y|\le Cd^2,\quad
 D\le C(|\Lambda|+d^2),\label{eq:macro-fit}\\
 \partial_y\log K_0&=2\Lambda\Gamma+O(d^2),\qquad
 \partial_y\Gamma=2\Lambda(1-\Gamma^2)+O(d^2).
 \label{eq:macro-ode}
\end{align}
Indeed, dropping $M_{\lambda b}$ on the measuring disk and
renormalizing position and speed costs $O_{C^8}(|\lambda|)$.

Suppose such graphs exist. Write $d=d_i$, $(\xi,\tau)=d(s,y)$
and $K=K_0$, $G=\Gamma$, $L=\Lambda/d$ in the new coordinates.
Where $D<1$ and $K\ge1/3$, \eqref{eq:fit-scale} gives
\[
 |\partial_{\xi,\tau}K|+K|L|\le CkD/d\le C_1 ,
\]
since $|\partial_{s,y}K_0|=|\nabla_g\log K_0|$ and $k\asymp K_0$.
Lifting radii from $0$, we have $1/2\le K\le2$ on a disk of
fixed positive rescaled radius. Indeed, while $K\ge1/3$,
$k$ stays bounded below up to a first point with $D=1$, contradicting
$kD\le Cd$. The lifts continue by completeness
as their intrinsic lengths are at most $3/d$ times the rescaled
lengths. Thus $D\le Cd$ on this disk. Proposition~\ref{prop:fit-natural}
with $\alpha=1$ and \eqref{eq:macro-fit} give
$d\le C(|\Lambda(0)|+d^2)$. Reversing both axes if necessary,
we have $L(0,0)\ge c>0$.

Fix $A>1+2C_1/c$ and $T>6A/c$. Continue the root along $\xi=0$
up to time $T$ or the first time $K$ reaches $1/2$ or $A$.
Denote the stopping time by $\tau_*$. For $2rC_1<1/6$ the same
argument gives disks of rescaled radius $2r$ about
every point of this segment, with $1/3<K<A+1$ and $D\le C_A d$.
The intrinsic lengths used are at most $3(T+2r)/d<R_i$ for large
$i$. On overlapping disks both lifts follow the same ray to
the midpoint of the centers, hence agree with their roots on
the connected overlap by local uniqueness. Since $Pd<r$, the
chords on the inner disks of radius $r$ agree as well. At each point of these
inner disks we apply Proposition~\ref{prop:fit-natural} on a
disk of natural radius $r/d$. Thus \eqref{eq:macro-fit} and
\eqref{eq:macro-ode} hold uniformly there.

Choose a continuous angle $\Theta(\xi,\tau)=\theta(\xi/d,\tau/d)$
on $|\xi|<r$, $0\le\tau\le\tau_*$. With $h=Pd/2$ we have
\[
 \frac1{\sqrt d}\int_0^{\sqrt d}L\,d\xi
 =\frac1{2ad\sqrt d}
 \left(\int_{\sqrt d-h}^{\sqrt d+h}-\int_{-h}^h\right)
 \Theta(\xi,\tau)\,d\xi .
\]
By \eqref{eq:macro-fit}, $|L_\xi|\le C_A$ and
$|\Theta_\tau|\le C_A d$. The left side differs from
$L(0,\tau)$ by $O_A(\sqrt d)$, and the $\tau$ derivative of
the right side is bounded by $4hC_A d/(2ad\sqrt d)$. Hence
$L(0,\tau)=L(0,0)+O_{A,T}(\sqrt d)$.

On the segment we now have $L\ge c/2$, so $K\le2C_1/c<A$.
Also $G\ge-C_A d$, whence by \eqref{eq:macro-ode}
$(\log K)_\tau=2LG+O_A(d)\ge-C_A d$. Thus
$K\ge\exp(-C_A dT)>1/2$ for large $i$, and $\tau_*=T$. But
\[
 (KG)_\tau=2KLG^2+2KL(1-G^2)+O_A(d)=2KL+O_A(d)\ge c/3
\]
contradicts $|KG|\le A$ and $T>6A/c$.
\end{proof}

\subsection{Limits with zero weighted nodal measure}\label{app:limits}

\begin{proposition}\label{prop:strip-classification}
Let $X:M\to\mathbb R^3$ be a connected complete smooth pointed
limit of entire Willmore graphs, with $v\ge0$ and
$v(\Delta+q)|H|=0$. Assume that for each $L<\infty$,
\begin{equation}\label{eq:limit-local}
 k(p)\le C_L(1+k(p'))\qquad
 \text{if }\ |\pi p-\pi p'|\le L.
\end{equation}
If $X$ is nonplanar and $v\not\equiv0$, then $X$ is a
free-elastica cylinder projecting onto the whole plane.
\end{proposition}

\begin{proof}
At centers with bounded $k$, \eqref{eq:limit-local} bounds $k$
on each fixed intrinsic ball. By Section~\ref{sec:prelim} we can
translate and pass to a complete smooth pointed limit. It inherits
\eqref{eq:limit-local} with $C_{L+1}$. Testing
$\int |H|(\Delta+q)(v\varphi)\,d\mu$ on compact sets preserves
the measure identity.
It is again a limit of entire graphs. Indeed, on the $j$th set
of a compact exhaustion we first fix the translated immersion
and comparison embedding, then approximate their composition
in $C^j$ to within $1/j$ by an entire graph in the same charts.

We call a limit vertical if $v\equiv0$. On any other nonplanar
limit, $v=0$ implies $\nabla v=0$ and $\Delta v>0$ by
Lemma~\ref{lem:jacobi-local}. At any zero of $H$ we must have
$v=0$, for otherwise $\mathcal N=0$ nearby and the minimum
principle for $|H|$ followed by analyticity gives $H\equiv0$,
contrary to Lemma~\ref{lem:app-sign}. Thus at each zero,
\[
 AT=0,\quad |T|=1,\quad \operatorname{tr} A=0
 \quad\Longrightarrow\quad A=0,\qquad
 -T(H)=\Delta v>0
\]
by \eqref{eq:angle-identities}. The nodes are regular curves
with constant horizontal normal. In \cite[proof of Theorem~5.3]{CLLW}
regularity follows from a quotient identity under integral
hypotheses.

\smallskip
\noindent\emph{Step 1. Injectivity of projection.}
On a vertical limit, $e$ is tangent, $Ae=0$ and $\nabla e=0$.
Its complete flow translates by $te$ and meets $h=0$ once on
each orbit, giving a metric product with this connected complete
level. On its arclength cover the horizontal profile has tangent
$\tau$ and curvature $\kappa=H$ satisfying $\kappa''=-\kappa^3/2$.
Unless straight, it has constant force
\[
 Bd=\tfrac12\kappa^2\tau+\kappa'n,\qquad
 |d|=1,\qquad B=\sqrt{(\kappa')^2+\kappa^4/4}>0
\]
by the Frenet equations. The phase curve
$(\kappa')^2+\kappa^4/4=B^2$ is a regular oval without equilibria.
Scaling lengths by $\sqrt B$ and starting at a simple zero
gives the cylinder of Section~\ref{sec:transfer} up to rigid
motion and orientation.
The axial speed $\kappa^2/(2B)$ has positive period integral
and isolated zeros. Hence the axial coordinate increases
strictly onto $\mathbb R$, excluding quotients, and the
transverse coordinate is $c\pm\kappa/B$.

Return to $M$. An arc mapping to a vertical segment is geodesic
in arclength. Completeness and analyticity extend it to a whole
vertical line. There $v=0$, $T=e$ and $dH/dh=-\Delta v<0$.
By \eqref{eq:limit-local}, $k$ is bounded along the line, so
$H$ has a nonzero limit at one end. By the mean value theorem
on successive unit intervals we find centers there with
$\Delta v\to0$. The translated limit is nonplanar with
$v=\Delta v=0$ at the center, hence a vertical cylinder by
Lemma~\ref{lem:jacobi-local}. We pull back the angle functions
and normalize their integrals on a fixed disk to one, possible
by analyticity and $v\not\equiv0$. The same lemma gives smooth
convergence along a subsequence on compact subsets of the whole cylinder to a
nonnegative Jacobi field of integral one on that disk. It
vanishes at the center where $\kappa\ne0$, contradicting
Theorem~\ref{thm:jacobi-positive}.

At a vertical tangent write $x=f(y,h)$ with $n_x=n\cdot e_x>0$.
Since $f_h=-v/n_x\le0$ and there are no vertical segments,
$f$ decreases strictly in $h$. Thus $\pi$ is a local
homeomorphism. Two preimages of a point would give disjoint
closed coordinate disks each of degree $\pm1$ over the point,
with projected boundaries missing it. Both degrees persist
on the approximating graphs, a contradiction. Hence $\pi$
maps $M$ homeomorphically onto $\Omega=\pi(M)$.

\smallskip
\noindent\emph{Step 2. Boundary profiles.}
As we approach a finite boundary point from $\Omega$,
\eqref{eq:limit-local} with a fixed reference point bounds $k$
at the lifts. Translate in height and take a limit. A nonvertical
limit would cover a neighborhood of the marked value by Step~1
(or directly for a plane), giving a lift in $M$ by degree.
The limit is therefore vertical. Its whole profile lies in
$\partial\Omega$. Indeed at an interior value, continuity of
$\pi^{-1}$ would force the height difference of two points
approaching distinct points on one ruling to tend to zero.

If the boundary is nonempty, each profile is a graph at bounded
distance from its axis, with $\Omega$ on one side by connectedness. The axes are
parallel, since otherwise one profile would meet both open
sides of the other. For two lower profiles $f,g$, both graphs
lie in $\overline\Omega\subset\{y\ge\max(f,g)\}$, so $f=g$.
The same holds for upper profiles. The axial
projection of $\Omega$ is an interval dense in the axis, hence
the whole axis. Thus opposite profiles cannot meet. Every
boundary point lies on a profile, so $\Omega$ is the plane,
one full side of a profile or the region between two profiles.
At each boundary point every cluster normal lies on the normal
line of the profile. Its component along that line stays away
from zero in a small connected one-sided neighborhood, fixing
the sign. The limiting normal is unique.

Each node projects to a whole component of a line in $\Omega$.
Its constant normal fixes the direction, $T(H)\ne0$ excludes
vertical tangents to the node, and Step~1 gives relative
closedness. At a finite endpoint the profile has zero curvature
and the normals agree, by taking the boundary limit along the node.

For a curved boundary take $x$ along its axis. On each compact
profile arc we obtain horizontal sections converging smoothly
to the arc by following $\pm(e\times n)/|e\times n|$ in the
translated charts. This follows from smooth dependence of the
flow, since the limiting denominator is one. At an inflection
$x=x_0$ the simple zero persists and the projected nodal lines
tend to $x=x_0$. Take a small ball there avoiding other inflections
and the opposite profile. Two points of the boundary arc in
this ball straddle $x=x_0$ by strict increase of $x$, hence
straddle each nearby line. Follow the line from its nearby
node to an intersection with the arc inside the ball. The
first boundary point must be the inflection, whose normal
fixes the line as $x=x_0$ even in tangential contact.

We thus obtain a nodal chord or ray at each inflection. Any
opposite boundary must be curved with the same inflection
abscissas, by matching normals at the other endpoints and
interchanging the boundaries. There are no further nodes.
A finite endpoint fixes the line as above, and a complete
line would be parallel to the axis by bounded displacement
and would cross a chord or ray. Between successive inflections,
take the sections above with a margin past both simple zeros
and truncate at the zeros. These crosscuts join the nodal
sides and converge smoothly to the boundary arc. Their interiors
lie between the sides by absence of further zeros and the
location of the midpoint.

For a constant vector $b$ put $v_b=n\cdot b$ and define $S_b$
by \eqref{eq:stream} with $v,T$ replaced by $v_b,\nabla(X\cdot b)$.
Then $\operatorname{div}S_b=0$ and, as in the proof of
\cite[Lemma~4.1]{CLLW},
\[
 S_b=-H^2\nabla u_b,\quad u_b=\frac{v_b}{H}+\frac{X\cdot b}{2}
 \quad(H\ne0).
\]
On the boundary cylinder, taking $d=e_x$ and
$n=\sigma(-\tau_y,\tau_x)$, $\sigma=\pm1$, we obtain from $Bd$
\[
 v_{e_y}=\sigma H^2/(2B),\qquad y=c-\sigma H/B,\qquad
 u_{e_y}=c/2\quad(H\ne0).
\]
Thus $S_{e_y}=0$ on the whole cylinder.

\smallskip
\noindent\emph{Step 3. Straight boundaries and a single node.}
On a projected node $x=0$ we have $n_x=1$ if $H>0$ to the
right and $n_x=-1$ otherwise, by $T(H)<0$ and $f_h=-v/n_x$
in Step~1. Thus consecutive parallel nodes have opposite normals.

In a band $0<x<a$ between a straight
boundary and its nearest node, or between consecutive nodes
far along an unbounded end, the intrinsic ball of radius
$r=\min(1,a/2)$ at the lift of $(a/2,y)$ misses the nodes
by projection. Lemma~\ref{lem:app-unweighted} gives $k\le C/r$
at its center. By \eqref{eq:limit-local} with $L=a+1$, $k$ is
bounded across the band, including its nodal sides, uniformly
in such $y$.

For the lift $U$ of any straight strip or half-plane in
$\Omega$ where $H$ has fixed nonzero sign, we claim
$\mu(U\cap B_r^g(p))\le Cr^2$ for all $p\in M$. Put
$t=\operatorname{sgn}(H)(h-h(p))$, so $\Delta t=|H|v\ge0$
in $U$. Multiply a standard base cutoff for $B_r(\pi p)$
supported in $B_{2r}(\pi p)$ by linear cutoffs vanishing
within $\delta$ of each edge and equal to one beyond $2\delta$.
The product $\eta$ satisfies $\int |D\eta|\,dx\,dy\le Cr$
since each transition occupies area $O(r\delta)$. Its lift
has compact support in $U$ by Step~1. Testing with
$\eta\min\{2r,\max\{t+r,0\}\}$ gives
\[
 \int_{U\cap\{|t|<r\}}\eta|T|^2\,d\mu
 \le 2r\int_U v|D\eta|\,d\mu\le Cr^2 ,
\]
since $|\pi_*T|\le v$ and $\pi_*(v\,d\mu)=dx\,dy$ on $\Omega$
by the area formula, also at critical points. On $B_r^g(p)$
both height and projection vary by less than $r$ from their
central values. Letting $\delta\downarrow0$
and adding $\int_{U\cap B_r^g(p)}v^2\,d\mu\le\pi r^2$ proves
the claim since $|T|^2+v^2=1$.

Suppose there is a straight boundary. Then $\Omega$ is a
half-plane or straight strip by Step~2. Every projected node
is a full line parallel to the boundary, since at a finite
endpoint the normals would force parallelism. Nodes exist by
Lemma~\ref{lem:app-sign}. Regularity excludes interior
accumulation, and alternation contradicts uniqueness of the
normal at any boundary accumulation point. Take the boundary
at $x=a$ and the nearest node at $x=0$, with $H>0$ on the
lift $U$ of $0<x<a$ after reflecting height if necessary.

On the base put $P=(1-n_x,-n_y)$. Testing $\Delta h=Hv$
against lifted functions gives $\operatorname{div}P=H$,
since $\pi_*T=-v(n_x,n_y)$. If the boundary normal were $e_x$,
then $P_1$ would vanish on both edges. Take
$\zeta_R(y)=\zeta(y/R)$ with $\zeta$ compactly supported and
equal to one near zero. Cutting off edge collars as above and
letting $\delta\downarrow0$ first, we get
\[
 \int\zeta_R^2(xH+P_1)\,dx\,dy
 =-2\int x\zeta_R\zeta_R'P_2\,dx\,dy
 \le\tfrac12\int\zeta_R^2 P_1\,dx\,dy+O(a^3/R).
\]
Indeed $P_1\to0$ uniformly on compact edge arcs and $P_2^2\le2P_1$.
Letting $R\to\infty$ contradicts $H>0$. Thus the boundary
normal is $-e_x$.

On $U\cap\{n_x=-1/2\}$ we have $H\ge c>0$. Otherwise the
curvature bound above lets us translate in $y$ and height
and take a limit in $x\le a$ with $H=0$, $n_x=-1/2$ at the
center. A complete plane in $x\le a$ would have normal $\pm e_x$.
On a nonplanar limit the zero is simple by the argument preceding
Step~1 or by the vertical profile equation. It persists, whereas
all nodal normals are $\pm e_x$. Set $w=(c/2-H)_+$ where
$n_x<-1/2$ in $U$, and zero elsewhere. This locally Lipschitz
function vanishes near the nodal side. Take $\eta_R$ equal to
one on $B_R^g(p)$, zero outside $B_{R^2}^g(p)$ and affine in
the logarithm of intrinsic distance in between. By completeness
$\eta_R^2w$ has compact support in $U$. Testing $\Delta H=-qH\le0$
and summing over dyadic annuli using the area bound, we get
\[
 \int_U\eta_R^2|\nabla w|^2\,d\mu
 \le4\int_U w^2|\nabla\eta_R|^2\,d\mu\le Cc^2/\log R .
\]
Thus $w$ is constant, hence zero, whereas $n_x\to-1$ and
$H\to0$ at the straight boundary.

If $\Omega=\mathbb R^2$, the nodes project to a nonempty locally
finite family of parallel lines by Lemma~\ref{lem:app-sign}
and regularity. Suppose there is only one, with normal $b$.
The two half-planes give $\mu(B^g_r(p))\le Cr^2$ at every center.
As in \cite[proof of Theorem~5.3]{CLLW} we use translation
along $b$. Since $v_b=1$ on the node,
$\operatorname{div}(\operatorname{sgn}(H)S_b)=\mathcal N$.
Define $\rho,\omega,P_R$ as in Lemma~\ref{lem:absorb} using
intrinsic distance from $p$ and mass $\mathcal N$.
For $L'\ge L$ with $cL'>1$, Lemma~\ref{lem:app-unweighted}
makes $L'/k$ inadmissible wherever $k>0$, so $k\le L'/\rho$.
Testing with $\omega^3$ by Lipschitz approximation gives
\[
 \int\omega^3\,d\mathcal N
 \le 3\int_{B_R^g(p)}\omega^2|S_b|\,d\mu
 \le C\int_{B_R^g(p)}\omega^2 P_R^2\,d\mu
\]
since $|S_b|\le Ck^2$. Dyadic summation gives
$\int_{B_t^g(z)}\operatorname{dist}_g(z,\cdot)^{-1}\,d\mu\le Ct$.
The proof of Lemma~\ref{lem:absorb} now yields
$\mathcal N(B^g_{R/2}(p))\le C/R$, impossible at a regular node.

\smallskip
\noindent\emph{Step 4. Rigidity on a nodal strip.}
Take adjacent projected nodes at $x=0,a$. Far along any
unbounded end the slices of the strip are full segments.
On slices $y=y_j$ escaping to this end choose points with
$n_x=0$ by alternation. By Step~3 we can translate in $y$
and height and take a limit. A limiting plane would contain
the $e_x$ direction. Arcs approximating a segment extending
past $[0,a]$ would cross a nodal side, contradicting convergence
of normals.

This nonplanar limit has nodes by Lemma~\ref{lem:app-unweighted}.
They are simple as before, hence have normals $\pm e_x$ by
persistence. Thus $x$ ranges over $\mathbb R$. Indeed, a vertical
cylinder advances parallel to $e_x$ by its force at a node.
Otherwise Step~3 excludes straight boundaries and any curved
boundary has axis parallel to $e_x$ by Step~2.

Join $x<0$ to $x>a$ in the limit by a compact embedded arc
with nonnodal endpoints and perturb it to meet $\{H=0\}$
transversely. Its finitely many simple zeros persist separately
on the transported arcs, with $|H|$ bounded below off their
neighborhoods. On each transported arc take the first $x=a$
and the last $x=0$ before it. Both nodal sides contain every
ordinate in the range $y=y_j+O(1)$. By injectivity of $\pi$
the crossings are zeros, consecutive since $0<x<a$ in between.
Passing to a subsequence fixes their indices and makes
the $y$-ranges disjoint. The resulting crosscuts converge
smoothly after translation, up to the endpoints, to an arc
with simple endpoint zeros and no interior zero.

Including the nodal sides, identify the projected strip with
$[0,a]\times(0,1)$. For two curved ends rescale $y$ linearly
between the boundary graphs, whose gap has positive minimum
on $[0,a]$. For one curved end subtract its graph first.
Map infinite intervals monotonically onto $(0,1)$. The cuts
escape uniformly to the respective ends by Step~2 or
$y=y_j+O(1)$. Take disjoint ordered subsequences. By Jordan
separation opposite cuts and the intervening side segments
bound compact regions exhausting the strip. Their lifts have
piecewise smooth boundaries by transversality.

For $b\perp e_x$, $v_b=0$ on both sides, so $u_b$ extends
smoothly across them by division and $S_b=0$ there. By the
divergence theorem the flux of $S_b$ across a cut oriented
towards a fixed end is independent of the cut and linear in
$b$. Choose a unit vector in its kernel. If an end is curved,
take $b=e_y$, since $S_{e_y}\to0$ on the cuts of bounded
length in Step~2. On each compact region $D$ between two cuts
we integrate $\operatorname{div}(u_b S_b)$ to obtain, with
outward conormal $\nu$ and arbitrary constants $c_C$,
\[
 \int_D H^2|\nabla u_b|^2\,d\mu
 =-\sum_C\int_C (u_b-c_C)\, S_b\cdot\nu\,ds .
\]
On the cuts the length, $|S_b|$ and the oscillation of $u_b$
are uniformly bounded. Translations add only constants to
$u_b$, and near either endpoint we divide $v_b$ and $H$ by
parameter distance to that endpoint. The resulting denominator
stays away from zero by transversality and smooth convergence.
Taking endpoint values for $c_C$ gives finite energy by exhaustion.

At an unbounded end each interior point of the limiting cut has
a small closed disk where $H\ne0$. Its transports meet the
strip and stay there since exit would cross a nodal side.
They escape to infinity in $y$, so their energies tend to zero.
Smooth convergence of $H^2|\nabla u_b|^2=|S_b|^2/H^2$ gives
$S_b=0$ on the limiting cut, including the endpoints by
continuity. Thus at both types of ends $S_b\to0$ uniformly
on the cuts. The boundary terms tend to zero and the energy
vanishes. Hence $u_b$ is constant, so
$Hh_b+2v_b=0$ for $h_b=X\cdot b-c_0$ with $c_0$ constant.
Differentiating transversely to the
sides gives $h_b=0$ there since $A=0$ and $\nabla H\ne0$.
As $y$ varies along a side, $b\ne\pm e_y$, excluding curved
ends. Reflect height, carrying $b$ along, if needed to have $H>0$
and choose the sign of $b=\beta e_y+\gamma e$ so that $\gamma>0$.

Set $f=-h_b$, $d=\gamma e_y-\beta e$ and $t=X\cdot d$.
On the crosscuts $|f|$ is bounded by their lengths since
$f=0$ on the sides. Hence $|t|\to\infty$ uniformly there by
$y=\gamma t+\beta(c_0-f)$. Scale a positive half-period of
$X_0$ to width $a$. Its height $F(x)$ vanishes at the endpoints
and satisfies $F''=-2(1+F'^2)/F$ in $(0,a)$, since before
scaling $1+F'^2=4/F^4$ and $F''=-8/F^5$.

If $\sigma(f-F)>0$ somewhere for $\sigma=\pm1$, then for
all small $\varepsilon>0$ the function
$\sigma(f-F)-\varepsilon\psi(t)$, $\psi(t)=\sqrt{1+t^2}$,
attains an interior maximum between sufficiently distant cuts,
with value bounded below by a fixed positive constant. There
$N=b+F'e_x+\sigma\varepsilon\psi'd$ is normal. Since
$N\cdot e\ge\gamma-\varepsilon|\beta|>0$ and $v\ge0$,
$N=|N|n$. Thus $Hf=2v_b$ gives $H|N|f=2$, in particular $f>0$.
Using $\Delta X=Hn$ at this maximum, we find
\begin{align*}
 0&\ge-\sigma H N\cdot n-\sigma F''(1-n_x^2)
               -\varepsilon\psi''(1-v_d^2)\\
  &=2\sigma\left(\frac{(1+F'^2)(1-n_x^2)}{F}-\frac1f\right)
               -\varepsilon\psi''(1-v_d^2),\\
 (1+F'^2)(1-n_x^2)&=1+\frac{\varepsilon^2\psi'^2 F'^2}{|N|^2}
   \in[1,1+\varepsilon^2].
\end{align*}
Since $\sigma(f-F)>0$, we get
$2|1-F/f|\le2\varepsilon^2+\varepsilon F$.
Then $F/f\to1$ and $|f-F|\to0$ by boundedness of $F$,
contradicting the fixed gap. Thus $f=F$, so $d$ is tangent
on the strip and everywhere by analyticity. Its complete flow
splits off a line as in Step~1. At a node the profile force
equals $\kappa'n$, hence is parallel to $e_x$. Thus $x$ ranges
strictly over $\mathbb R$, and $d\cdot e_y=\gamma>0$ gives
projection onto the whole plane.
\end{proof}

\subsection{A lower bound for nodal mass on base disks}
For bounded slope, Chen, Lamm, Li and Wu \cite[Proposition~3.2]{CLLW} control $|D^2u|$
by inverse radius and the mass of $\pi_*\mathcal N$. For arbitrary
slope we control $kD$ by the smaller measure $m$.

\begin{proposition}\label{prop:detect}
There are absolute $L_0,c_0>0$ such that on any smooth entire
Willmore graph, with $f=kD$, we have
\begin{equation}\label{eq:detect}
 m\big(B_{\frac{L_0}{f(p)}}(\pi p)\big)\ge c_0 f(p)
                  \qquad\text{if }f(p)>0 .
\end{equation}
In particular $r\,m(B_r(\pi p))\le1$ implies $f(p)\le C/r$.
\end{proposition}

\begin{proof}
We use the doubling argument of
\cite[Lemma~5.1]{PQS} as in \cite[Proposition~3.2]{CLLW}.
If \eqref{eq:detect} fails, choose $p$ with
$m(B_{2i/f(p)}(\pi p))<f(p)/i$. Starting at $q=p$, replace
$q$ by a lift over $B_{i/f(q)}(\pi q)$ with more than twice
its $f$ value whenever possible. By geometric summation all
test disks lie in the initial disk, where $f\le k$ is bounded.
Thus the process stops. Translate the final $q$ to zero and
dilate by $k(q)$. Since $f$ and mass scale as inverse length,
with $d_i=D(0)>0$ and $R=i/d_i$ we get
\[
 k(0)=1,\qquad kD\le2d_i\quad\text{over }B_R,\qquad
 m(B_R)<d_i/i.
\]
If $d_i\to0$ along a subsequence, then $K_0(0)\asymp1$ by
\eqref{eq:fit-scale}. Dilating by $K_0(0)$ contradicts
Lemma~\ref{lem:macro}, since intrinsic balls project into
base disks of the same radius and $R d_i=i$.

We may therefore assume $d_i\ge\delta>0$. Comparison with the
origin in Proposition~\ref{prop:base-comparison} bounds $k$
over each fixed base disk, hence on each fixed intrinsic ball.
By Section~\ref{sec:prelim} we obtain a complete smooth pointed
limit with $k(0)=1$, $v\ge0$. For any fixed pair at projected
distance at most $L$, the approximating base segments eventually
have length at most $L+1$ and unit margin in $B_R$. Thus
\eqref{eq:limit-local} holds with a constant independent of the
pair. Transport a test $\varphi$ by the comparison embeddings
on a neighborhood of its compact support and extend by zero.
Eventually its support projects into $B_R$, so
\[
 \left|\int |H_i|(\Delta_i+q_i)(v_i\varphi_i)\,d\mu_i\right|
 \le\|\varphi\|_\infty m_i(B_R)\longrightarrow0 .
\]
Smooth convergence on the fixed support gives $v(\Delta+q)|H|=0$.

By Proposition~\ref{prop:strip-classification} and the vertical
case in Step~1 of its proof, the limit is a cylinder. Dilate by
the square root of the profile force magnitude, start at a zero
with $H_s=-1$ and orient the ruling to match the normal. This
gives $X_0$ up to rigid motion. The opposite nodal normals and
$v\ge0$ force horizontal advance. Since $K_0=1$ on $X_0$,
the dilation factor is $K_{0,\infty}(0)$ and the centered model
satisfies \eqref{eq:fit-calibration}.

In centered natural coordinates on a cylinder disk slightly
larger than $\overline B_{R_0}$, pull back $Q_i$ and the complex
structures by the comparison embeddings. Choose fourth roots of
$-16Q_i$ with value near $1$ on $\partial_s$. By complex linearity
these closed forms converge smoothly to $ds+i\,dy$. Their centered
primitives are injective by $C^1$ closeness to the identity on
the convex disk and cover $\overline B_{R_0}$ by degree. Smooth
convergence of the inverse charts now gives $D(0)\to0$,
contradicting $D(0)\ge\delta$.

Finally, if $r m(B_r(\pi p))\le1$, either $r f(p)\le L_0$
or disk inclusion gives $c_0f(p)\le m(B_r(\pi p))\le1/r$.
\end{proof}

\section{The flux estimate}\label{sec:flux}

We now prove \eqref{eq:target}. In oriented conformal coordinates
$S=U\nabla H-H\nabla U$ gives $z_s=HU_y-UH_y$.
Translations preserve $dz$ and dilations by $c$ multiply it by
$c^{-1}$. For $b\perp e$, \eqref{eq:opening-mobius} gives
$\widetilde U-U=-2hC_b/\mathcal D+2hC_b/\mathcal D=0$.

Fix $p$ with $D(p)<1$ and set $K_*=K_0(p)$. Suppose that after dilation
by $K_*$ the hypotheses of Proposition~\ref{prop:fit-natural}
hold with parameter $d$ and $v>0$. We take $V$ as in
Section~\ref{sec:relative} and use the original scale for $H,z$.
Write $s=\sigma_j(y)$ for the successive zeros of $H$ and put
$z_j(y)=z(\sigma_j(y),y)$. We use one approximation
\eqref{eq:fit-model} on a fixed rectangle $\mathcal U'$ about
the central unit square $\mathcal U$ in natural coordinates.
We include the disk defining $V$ and, over the $y$-interval of
$\mathcal U$, each strip meeting $\mathcal U$ and its two
neighbors. The shifts in \eqref{eq:fit-model} are bounded, so
we can choose $\mathcal U'$ independently of $p$.

\begin{lemma}\label{lem:second-diff}
On each fixed common $y$-interval $I$ of three consecutive nodal
curves we have
\[
 \sup_I|z_{j-1}-2z_j+z_{j+1}|\le C K_*d^2,\qquad
 \int_I|z'_j|\,dy\le C K_* Vd^2 .
\]
The unit tangents to the zero curves satisfy $|\pi_*\tau|\le CV$.
\end{lemma}
\begin{proof}
We first compute on $M_{\lambda b}(X_0)$, where
$e=(0,\beta,\gamma)$ and $b=(0,\gamma,-\beta)$. By
\eqref{eq:opening-mobius},
\begin{align*}
 \widetilde U&=-\tfrac12\beta y\kappa,\\
 \widetilde H&=-\kappa(1+2\lambda\gamma y)
                 +\lambda^2(4D_0-|X_0|^2\kappa),\\
 \widetilde H\widetilde U_y-\widetilde U\widetilde H_y
 &=\tfrac12\beta\kappa^2(1+2\lambda\gamma y-2\lambda\gamma y)
      +O(\lambda^2).
\end{align*}
As $dz$ involves only three derivatives of the immersion,
\eqref{eq:fit-model} gives
\[
 \frac c{K_*}H=-\kappa(s+t)(1+2\lambda\gamma(y+u))+O_{C^1}(d^2),
 \qquad
 \frac c{K_*}z_s=\tfrac\beta2\kappa(s+t)^2+O(d^2).
\]
The zeros are simple, so $\sigma_j=s_j-t+O_{C^1}(d^2)$ and
\[
 \frac c{K_*}(z_{j+1}-z_j)
   =\frac\beta2\int_{s_j}^{s_{j+1}}\kappa^2\,ds+O(d^2)
   =\beta x(\ell)+O(d^2).
\]
Subtracting consecutive increments proves the first bound.
On the nodal curves $S=v\nabla H$, so $|z_j'|\,dy=v|\nabla H|\,d\ell_g$
and the second bound follows by rescaling
Corollary~\ref{cor:relative-node}. Finally
\[
 |\pi_*\tau|^2=1-(T\cdot\tau)^2
      =v^2+\frac{(TH)^2}{|\nabla H|^2}\le CV^2 ,
\]
since $|\nabla H|\ge c'K_*^2$ there and
\eqref{eq:angle-identities}, \eqref{eq:relative-angle} give
$v+K_*^{-2}|TH|\le CV$.
\end{proof}

On $\sigma_j(y)<s<\sigma_{j+1}(y)$ we subtract the mean of the
two endpoint values and set
\[
 \Phi=\operatorname{sgn}(H)\left(z-\tfrac12(z_j+z_{j+1})\right).
\]
By Lemma~\ref{lem:fit-geometry} the profile directions agree on
overlaps up to reversal. Once we align the fourth roots $\alpha$
at a common point, the two profile curves solve
$\alpha(\dot\gamma)=1$ on the same covering space. Uniqueness
up to the first zero in either direction gives the same unordered
pair of endpoints. Thus $\Phi$ agrees on overlaps and is independent
of the additive constant of $z$. Also $|\Phi|\le CK_*$ by the
bound on $z_s$.

The jump (right trace minus left) and the interior differential satisfy
\[
 |[\Phi]_j|=\tfrac12|2z_j-z_{j-1}-z_{j+1}|,\qquad
 W-d\Phi=\tfrac12\operatorname{sgn}(H)(z'_j+z'_{j+1})\,dy .
\]
For a lifted $C^1$ test function with $|D\eta|\le L$ on the base, the jump
part of $d\Phi\wedge d\eta$ along the curve is
\[
 [\Phi]_j\,\delta(s-\sigma_j(y))
 \underbrace{(\eta_y+\sigma'_j\eta_s)}_{\frac{d}{dy}\eta(\sigma_j(y),y)}
 \,ds\wedge dy .
\]
Since $d\ell_g=K_0^{-1}\sqrt{1+|\sigma'_j|^2}\,dy\le CK_*^{-1}dy$,
Lemma~\ref{lem:second-diff} bounds the total variation by
\[
 L\int |[\Phi]_j|\,|\pi_*\tau|\,d\ell_g
 \le CL(K_*d^2)V K_*^{-1}=CLVd^2 .
\]
The interior terms satisfy the same bound since
$|\eta_s|\le CL/K_*$ and $\int_I|z'_j|\le CK_*Vd^2$.
Only a bounded number of strips meet $\mathcal U$. Thus
\begin{equation}\label{eq:good-pair}
 \int_{\mathcal U}|(W-d\Phi)\wedge d\eta|
 \le CLVd^2\le CL(K_*d)^2\int_{\mathcal U'}v\,d\mu .
\end{equation}
For the last inequality we use $ds\,dy\asymp K_*^2d\mu$
in the coordinates defining $V$. The fixed rectangles are
embedded by $C^1$ convergence on larger rectangles to an embedded
cylinder.

\begin{proof}[Proof of Theorem~\ref{thm:main}]
Suppose $m\ne0$. Fix $R>0$ and take $\eta=\omega^3$.
Since $\rho\,m(B_\rho(x))\le1$, Proposition~\ref{prop:detect}
and the Lipschitz estimates in Section~\ref{sec:prelim} give
\begin{equation}\label{eq:fund}
 kD\le C P_R,\qquad |D P_R|\le P_R^2\quad\text{a.e.},
 \qquad |D\eta|\le3\omega^2 .
\end{equation}
We identify $p$ with its projection when evaluating base
functions. On $B_{1/(2P_R(p))}(\pi p)$ we have
$P_R\asymp P_R(p)$ and $\omega\asymp\omega(p)$ since
$P_R^{-1}\le\omega$ and both are $1$-Lipschitz. Dilating by
$4P_R(p)$ gives a disk of radius two with $kD$ bounded.
Applying Proposition~\ref{prop:base-comparison} in both directions,
we obtain
\[
 k(q)+P_R(p)\asymp k(p)+P_R(p)
 \qquad\text{if }|\pi q-\pi p|<1/(4P_R(p)).
\]
For a large constant $M$ put
\[
 E=\{x\in B_R:k(x)\le MP_R(x)\},\qquad
 \chi(x)=\min\{1,4P_R(x)\operatorname{dist}(x,E)\}.
\]
Since $k$ is bounded over $\overline B_R$ and $P_R\ge\omega^{-1}$,
$\chi$ vanishes near $\partial B_R$. By \eqref{eq:fund},
$|D\chi|\le5P_R$ a.e. On $\{\chi<1\}$ a point of $E$ lies
within $1/(4P_R(p))$ of $\pi p$, so $k\le C_M P_R$.

Near $\operatorname{supp}\chi$ we have $k(p)>MP_R(p)/2$.
On $B^g_{1/(4P_R(p))}(p)$ the comparison gives
\[
 k\asymp k(p),\qquad D\le CP_R(p)/k(p),\qquad K_0\asymp k(p).
\]
For $K_*=K_0(p)$ and $d=P_R(p)/K_*$ we therefore have a
disk of radius $c'/d$ in natural coordinates. After dilation by $K_*$ we can
apply Proposition~\ref{prop:fit-natural} with $\alpha=1$.
The comparison constants are independent of $M$ above a fixed
threshold. We fix the rectangles before choosing $M$ large
enough for \eqref{eq:good-pair}, using $d\le C/M$.

A finite cover of $\operatorname{supp}\chi$ by the inner
squares shows that $\chi\Phi$, extended by zero, is of bounded
variation with compact support. Since $\eta\in C^2$,
$\int_\Sigma d(\chi\Phi)\wedge d\eta=0$. The product rule,
including the jumps, gives by \eqref{eq:global-pair}
\begin{equation}\label{eq:subtract}
 \int \omega^3\,dm=\int_\Sigma
 \big((1-\chi)W-\Phi\,d\chi+\chi(W-d\Phi)\big)\wedge d\eta .
\end{equation}
For the first term we use
\[
 W\wedge d\eta=-\operatorname{sgn}(H)S\cdot\nabla\eta\,d\mu,\qquad
 \operatorname{sgn}(H)S
 =2v\nabla|H|-\nabla(v|H|)-\tfrac12 H|H|T .
\]
Integration by parts gives
\[
 \int_\Sigma(1-\chi)\nabla(v|H|)\cdot\nabla\eta\,d\mu
 =-\int_\Sigma v|H|\big((1-\chi)\Delta\eta
               -\nabla\chi\cdot\nabla\eta\big)\,d\mu .
\]
Since $|D^2\eta|\le C\omega$ and $\Delta X=Hn$,
$|\Delta\eta|\le C(\omega+k\omega^2)$. With $|T\eta|\le v|D\eta|$
and $v\,d\mu=dx$ we get
\[
 \left|\int_\Sigma(1-\chi)W\wedge d\eta\right|
 \le C\int_{B_R\cap\{\chi<1\}}
    (\omega^2 k^2+\omega k+\omega^2 kP_R)\,dx
 \le C_M\int_{B_R}\omega^2 P_R^2\,dx .
\]
The same bound holds for the second term since
$|d\chi\wedge d\eta|\le |D\chi||D\eta|\,dx$ and
$|\Phi|\le Ck\le C_M P_R$ almost everywhere on $\{D\chi\ne0\}$.

We cover $\{\chi>0\}$ by intrinsic balls of radii $c_2/k(p)$
with disjoint concentric fifths, using the fivefold covering
lemma. By metric comparison we can fix $c_2,C_2$ so that
$B^g_{c_2/k(p)}(p)\subset\mathcal U\subset\mathcal U'
\subset B^g_{C_2/k(p)}(p)$.
Take $M>4C_2$. For rectangles $\mathcal U'$ containing the
same point $x$, all central scales are comparable to $k(x)$.
Fix one center $p_0$ and put $k_0=k(p_0)$. The disjoint fifths
each contain an embedded disk of area at least $c/k_0^2$ and
lie in $B^g_{B/k_0}(p_0)$ for fixed $B$. Take $C$ larger than twice
the upper bound for $K_0/k_0$ on $B^g_{1/(4P_R(p_0))}(p_0)$.
For $M$ sufficiently large the disk $B_{CB}$ in natural coordinates
maps into this latter ball, where $K_0\asymp k_0$. Minimizing
segments of length $<B/k_0$ lift to curves of natural length
$<CB/2$. Thus
$\mu(B^g_{B/k_0}(p_0))\le\int_{B_{CB}}K_0^{-2}\,ds\,dy\le C_B/k_0^2$,
which bounds the overlap. On each $\mathcal U'_p$, $\omega,P_R$
are comparable to their central values. Summing
\eqref{eq:good-pair} with $L=C\omega(p)^2$ gives
\[
 \int_\Sigma\chi\,|(W-d\Phi)\wedge d\eta|
 \le C\sum_p\omega(p)^2 P_R(p)^2\int_{\mathcal U'_p}v\,d\mu
 \le C\int_{B_R}\omega^2 P_R^2\,dx .
\]
This proves \eqref{eq:target} uniformly in $R$. By
Lemma~\ref{lem:absorb}, $m(B_{R/2})\le C'/R$, contrary to
$m\ne0$ as $R\to\infty$. Thus $m=0$.
Since $v>0$ locally uniformly and $\pi$ is a diffeomorphism, $\mathcal N=0$. Lemma~\ref{lem:app-sign}
gives $A=0$, so $u$ is affine.
\end{proof}

In particular every entire Willmore graph has index zero. On a
plane $H=0$ and $\dot H=\Delta\varphi$, whence
$\delta^2\mathcal W(\varphi)=\tfrac12\int_\Sigma(\Delta\varphi)^2\,d\mu>0$
for every nonzero compactly supported normal speed $\varphi$.

\vspace{2mm}
\noindent\textbf{Acknowledgements.}  Yong Luo was supported by the National Natural Science Foundation of China (Grant Nos. 12671062, 12571055). Linlin Sun was supported by the National Natural Science Foundation of China (Grant Nos. 12571055 and 12671062), the Natural Science Foundation of Hunan Province (Grant No. 2026JJ20014), the 111 Project (Grant No. D23017), and the Program for Science and Technology Innovative Research Team in Higher Educational Institutions of Hunan Province, China.
\vspace{2mm}

\noindent\textbf{Use of AI.} We made substantial use of
OpenAI's ChatGPT and Codex in developing the proof, checking
arguments and references, and drafting and revising the manuscript.
We take full responsibility for its contents.


\begin{thebibliography}{99}
\setlength{\itemsep}{.16\baselineskip plus .4pt minus .35pt}
\bibitem{BJ}
M.~Bergner and R.~Jakob,
\href{https://doi.org/10.1007/s10455-013-9391-z}{\emph{Sufficient conditions
for Willmore immersions in $\mathbb R^3$ to be minimal surfaces}},
Ann. Global Anal. Geom. \textbf{45} (2014), no.~2, 129--146.
\href{https://doi.org/10.1007/s10455-013-9397-6}{Erratum},
Ann. Global Anal. Geom. \textbf{45} (2014), no.~2, 147--150.

\bibitem{Bernard}
Y.~Bernard,
\href{https://doi.org/10.1515/acv-2014-0033}{\emph{Noether's theorem
and the Willmore functional}},
Adv. Calc. Var. \textbf{9} (2016), no.~3, 217--234.

\bibitem{Bernstein}
S.~Bernstein,
\href{https://www.mathnet.ru/eng/khmo15}{\emph{Sur un th\'eor\`eme
de g\'eom\'etrie et son application aux \'equations aux d\'eriv\'ees
partielles du type elliptique}} (in Russian),
Comm. Soc. Math. Kharkow (2) \textbf{15} (1915), no.~1, 38--45.

\bibitem{Bryant}
R.~L.~Bryant,
\href{https://doi.org/10.4310/jdg/1214438991}{\emph{A duality theorem
for Willmore surfaces}},
J. Differential Geom. \textbf{20} (1984), no.~1, 23--53.

\bibitem{CL}
J.~Chen and T.~Lamm,
\href{https://doi.org/10.1007/s12220-011-9264-2}{\emph{A Bernstein type
theorem for entire Willmore graphs}},
J. Geom. Anal. \textbf{23} (2013), no.~1, 456--469.

\bibitem{CLLW}
J.~Chen, T.~Lamm, Y.~Li and Y.~Wu,
\emph{A Bernstein theorem for Willmore graphs},
preprint (2026), \href{https://arxiv.org/abs/2612.20967v1}{arXiv:2612.20967v1}.

\bibitem{CLi}
J.~Chen and Y.~Li,
\href{https://doi.org/10.1007/s12220-016-9694-y}{\emph{Radially
symmetric solutions to the graphic Willmore surface equation}},
J. Geom. Anal. \textbf{27} (2017), no.~1, 671--688.

\bibitem{DD}
K.~Deckelnick and G.~Dziuk,
\href{https://doi.org/10.4171/IFB/134}{\emph{Error analysis of a finite
element method for the Willmore flow of graphs}},
Interfaces Free Bound. \textbf{8} (2006), no.~1, 21--46.

\bibitem{DG}
K.~Deckelnick and H.-Ch.~Grunau,
\href{https://doi.org/10.1007/s00526-007-0089-6}{\emph{Boundary value
problems for the one-dimensional Willmore equation}},
Calc. Var. Partial Differential Equations \textbf{30} (2007), no.~3, 293--314.

\bibitem{dCP}
M.~do Carmo and C.~K.~Peng,
\href{https://doi.org/10.1090/S0273-0979-1979-14689-5}{\emph{Stable
complete minimal surfaces in $\mathbb R^3$ are planes}},
Bull. Amer. Math. Soc. (N.S.) \textbf{1} (1979), no.~6, 903--906.

\bibitem{FCS}
D.~Fischer-Colbrie and R.~Schoen,
\href{https://doi.org/10.1002/cpa.3160330206}{\emph{The structure of
complete stable minimal surfaces in $3$-manifolds of non-negative
scalar curvature}}, Comm. Pure Appl. Math. \textbf{33} (1980), no.~2, 199--211.

\bibitem{GT}
D.~Gilbarg and N.~S.~Trudinger,
\href{https://doi.org/10.1007/978-3-642-61798-0}{\emph{Elliptic partial
differential equations of second order}}, Classics in Mathematics,
Springer-Verlag, Berlin, 2001, reprint of the 1998 edition.

\bibitem{LM}
T.~Lamm and J.~Metzger,
\href{https://doi.org/10.1016/j.anihpc.2012.10.003}{\emph{Minimizers of
the Willmore functional with a small area constraint}},
Ann. Inst. H. Poincar\'e C Anal. Non Lin\'eaire \textbf{30} (2013),
no.~3, 497--518.

\bibitem{LMR}
T.~Lan, D.~Martino and T.~Rivi\`ere,
\href{https://doi.org/10.4208/jms.v59n1.26.05}{\emph{The analysis of
Willmore surfaces and its generalizations in higher dimensions}},
J. Math. Study \textbf{59} (2026), no.~1, 80--188.

\bibitem{Li}
Y.~Li,
\href{https://doi.org/10.1007/s12220-015-9631-5}{\emph{Some remarks on
Willmore surfaces embedded in $\mathbb R^3$}},
J. Geom. Anal. \textbf{26} (2016), no.~3, 2411--2424.

\bibitem{LY}
Y.~Li and H.~Yin,
\emph{On the ends of Willmore surfaces with curvature decay},
preprint (2026), \href{https://arxiv.org/abs/2606.01534v1}{arXiv:2606.01534v1}.

\bibitem{LS}
Y.~Luo and J.~Sun,
\href{https://doi.org/10.1007/s12220-012-9387-0}{\emph{Remarks on
a Bernstein type theorem for entire Willmore graphs in $\mathbb R^3$}},
J. Geom. Anal. \textbf{24} (2014), no.~3, 1613--1618.

\bibitem{Morrey}
C.~B.~Morrey, Jr.,
\href{https://doi.org/10.1007/978-3-540-69952-1}{\emph{Multiple integrals
in the calculus of variations}}, Grundlehren Math. Wiss., vol.~130,
Springer-Verlag, Berlin, 1966.

\bibitem{Pog}
A.~V.~Pogorelov,
\href{https://www.mathnet.ru/eng/dan44703}{\emph{On the stability of
minimal surfaces}} (in Russian), Dokl. Akad. Nauk SSSR \textbf{260}
(1981), no.~2, 293--295.

\bibitem{PQS}
P.~Pol\'a\v{c}ik, P.~Quittner and Ph.~Souplet,
\href{https://doi.org/10.1215/S0012-7094-07-13935-8}{\emph{Singularity
and decay estimates in superlinear problems via Liouville-type
theorems. I. Elliptic equations and systems}},
Duke Math. J. \textbf{139} (2007), no.~3, 555--579.

\bibitem{Rigoli}
M.~Rigoli,
\href{https://seminariomatematico.polito.it/rendiconti/cartaceo/44-3/427.pdf}{\emph{On a conformal Bernstein's type property}},
Rend. Sem. Mat. Univ. Politec. Torino \textbf{44} (1986), no.~3, 427--436.

\bibitem{Riv}
T.~Rivi\`ere,
\href{https://doi.org/10.1007/s00222-008-0129-7}{\emph{Analysis
aspects of Willmore surfaces}},
Invent. Math. \textbf{174} (2008), no.~1, 1--45.
Preprint version, \href{https://arxiv.org/abs/math/0612526}{arXiv:math/0612526}.

\bibitem{Smith}
G.~Smith,
\href{https://doi.org/10.5802/afst.1168}{\emph{An Arzel\`a--Ascoli
theorem for immersed submanifolds}},
Ann. Fac. Sci. Toulouse Math. (6) \textbf{16} (2007), no.~4, 817--866.

\bibitem{SZ}
C.~D.~Sogge and S.~Zelditch,
\href{https://doi.org/10.4310/MRL.2011.v18.n1.a3}{\emph{Lower bounds on
the Hausdorff measure of nodal sets}}, Math. Res. Lett. \textbf{18}
(2011), no.~1, 25--37.

\bibitem{Wu}
Y.~Wu,
\href{https://doi.org/10.1007/s12220-023-01264-3}{\emph{Classification
of Willmore surfaces with vanishing Gaussian curvature}},
J. Geom. Anal. \textbf{33} (2023), no.~7, Paper No.~209.
\end{thebibliography}
\end{document}